\documentclass{article}

\usepackage{arxiv}

\usepackage[utf8]{inputenc}
\usepackage[T1]{fontenc}
\usepackage[english]{babel}
\usepackage{amsmath,amssymb,amsthm}
\usepackage{listings}
\usepackage{xcolor}

\theoremstyle{definition}
\newtheorem{definition}{Definition}

\theoremstyle{plain}
\newtheorem{lemma}{Lemma}
\newtheorem{theorem}{Theorem}
\newtheorem{proposition}{Proposition}
\newtheorem{corollary}{Corollary}
\newtheorem{remark}{Remark}

\usepackage[bookmarks=false, pdfpagelabels=false]{hyperref}
\usepackage{longtable}
\usepackage{graphicx}
\usepackage{tikz}
\usetikzlibrary{arrows.meta, decorations.pathreplacing, positioning, shapes.geometric, patterns.meta}
\usepackage[justification=centering]{caption}

\title{On the Zeros of the Riemann Zeta Function on Special Anchor Gram Intervals}

\author{
 Kirill V.~Kapitonets \\
 Bauman MSTU, Graduate 1990\\
 MCC EuroChem\\
 Moscow\\
 Russian Federation\\
 \texttt{kkapitonets@live.com} \\
}

\begin{document}

\maketitle

\begin{abstract}
We investigate the distribution of the nontrivial zeros of the Riemann zeta function using \emph{special Gram intervals} $\mathcal{G}_r^{(\ell)} = (t_{r-1}, t_{r+\ell-1}]$ ($\arg\zeta(\tfrac{1}{2} + it_j + 0) = 0$) and \emph{anchor points} $\bar{t}_k$ ($\theta(\bar{t}_k) = (k - \tfrac{3}{2})\pi$). We establish that the number of nontrivial zeros (counted with multiplicity) equals the interval length ($\Delta N = \ell$), prove a countable disjoint partition of the half-line $(t_0, \infty)$, and construct index-preserving global bijections $\Phi(\gamma_m) = t_m$ and $\bar{\Phi}(\gamma_m) = \bar{t}_m$. Classifying pairs of consecutive counted ordinates relative to anchor intervals yields four states $A_1, A_2, A_3, A_4$ governed by the regular chain grammar $A_4 \, (A_3^{*}) \, A_1 \, (A_2^{*}) \, A_4$, which singles out \emph{special anchor Gram intervals} $\bar{\mathcal{G}}_{k+1}^{(m)}$. We show that zeros can move off the critical line $\sigma = \tfrac{1}{2}$ inside $\bar{\mathcal{G}}_{k+1}^{(m)}$ only when trajectories of $\operatorname{Re}(\zeta(\sigma + it)e^{i\theta(t)}) = 0$ close into a loop. Using the Euler--Maclaurin summation formula, we derive a binomial-Euler expansion of this function with truncation threshold $K = \lceil 2N\log N \rceil$ and formulate a finite-step criterion for the preservation of simple zeros. All main results are formally verified in \textbf{Lean~4} (\textbf{Mathlib}).
\end{abstract}


\section{Introduction}
\label{sec:introduction}

The study of the distribution of the nontrivial zeros of the Riemann zeta function $\zeta(s)$ ($s = \sigma + it$) in the critical strip $0 < \sigma < 1$ is closely tied to the behavior of the Riemann--Siegel theta function $\theta(t)$ and the Gram points $t_k$, defined by the condition $\theta(t_k) = (k - 1)\pi$~\cite{Gram1903, Edwards1974}. According to Gram's classical observation and the Riemann--von Mangoldt formula, on the initial segment of the critical line each elementary Gram interval $G_k = (t_{k-1}, t_k]$ contains exactly one nontrivial zero of $\zeta(\tfrac{1}{2} + it)$ (known as \emph{Gram's law}). However, as the ordinate $t$ grows, Gram's law fails infinitely often~\cite{Titchmarsh1935, Selberg1946}, manifesting in the appearance of Gram intervals containing either no zeros or two or more zeros (including close Lehmer pairs~\cite{Lehmer1956}).

The present paper develops a rigorous combinatorial and analytical framework on the critical line and in the critical strip to address two interrelated questions:
\begin{enumerate}
  \item \emph{What is the geometric and analytical mechanism governing any potential shift of the nontrivial zeros of the zeta function off the critical line $\sigma = \tfrac{1}{2}$?}
  \item \emph{Which analytical conditions control the retention of zeros on the critical line as level curves evolve from the region $\sigma \to +\infty$ toward $\sigma = \tfrac{1}{2}$?}
\end{enumerate}

The paper is structured into four sequential sections, each building directly on the results of the preceding one:

\begin{itemize}
  \item In \textbf{Section~\ref{sec:special_gram_intervals}}, we introduce \emph{special Gram intervals} $\mathcal{G}_r^{(\ell)} = (t_{r-1}, t_{r+\ell-1}]$, at the endpoints of which the argument increment of the zeta function vanishes ($\arg\zeta(\tfrac{1}{2} + it_j + 0) = 0$). We prove that the total number of nontrivial zeros (counted with multiplicity) in the critical strip over such an interval equals its length $\ell$, establish additivity of special intervals, and—relying on Selberg's theorem on sign changes of the remainder term $S(t)$~\cite{Selberg1946}—prove a countable disjoint partition of the half-line $(t_0, \infty)$ into special Gram intervals. Constructing mutually inverse index maps yields an index-preserving global bijection $\Phi(\gamma_m) = t_m$ between the counted zero ordinates and the Gram points.

  \item In \textbf{Section~\ref{sec:anchor_points}}, we introduce \emph{anchor points} $\bar{t}_k$, defined by half-integer values of the theta function $\theta(\bar{t}_k) = (k - \tfrac{3}{2})\pi$, and establish a global bijection $\bar{\Phi}(\gamma_m) = \bar{t}_m$. Classifying the relative positions of consecutive counted ordinates with respect to anchor intervals $\bar{G}_k = (\bar{t}_k, \bar{t}_{k+1}]$ leads to four states $A_1, A_2, A_3, A_4$ with strict one-step transition rules and regular chain grammar $A_4 \, (A_3^*) \, A_1 \, (A_2^*) \, A_4$. We show that each such transition segment generates a \emph{special anchor Gram interval} $\bar{\mathcal{G}}_{k+1}^{(m)} = (t_k, t_{k+m}]$, inheriting all properties of special Gram intervals.

  \item In \textbf{Section~\ref{sec:zero_shift_mechanism}}, we embed the one-dimensional picture into the critical strip via the function $W(\sigma, t) = \zeta(\sigma + it)e^{i\theta(t)} = U(\sigma, t) + iV(\sigma, t)$. We show that as $\sigma \to +\infty$, the zero level curves $U(\sigma, t) = 0$ and $V(\sigma, t) = 0$ asymptotically approach the horizontal lines of anchor points $\bar{t}_k$ and Gram points $t_k$, respectively. Using the exact zero-count conservation law $\Delta N = m$ on a special anchor Gram interval $\bar{\mathcal{G}}_{k+1}^{(m)}$ (Sections~\ref{sec:special_gram_intervals} and~\ref{sec:anchor_points}), we prove that zeros can leave the critical line only if at least two trajectories of the real part $U(\sigma, t) = 0$ close into a loop, which in turn requires a critical (saddle) point $\nabla U = (0, 0)$ on the level $U = 0$ at the moment of topological bifurcation.

  \item In \textbf{Section~\ref{sec:U_trajectories_analysis}}, using the Euler--Maclaurin summation formula (in Titchmarsh's form~\cite{Titchmarsh1935}), we derive a binomial-Euler representation of $U(\sigma, t)$, prove exponential decay of its tail, and determine an explicit truncation threshold $K = \lceil 2N\log N \rceil$ ($N = \lfloor t/\pi \rfloor$) ensuring that the tail is absorbed by the $O(t^{-1-\sigma})$ remainder. On this basis, we construct a chain of approximating functions $U^{(q)}(t)$ across micro-steps and formulate a finite-step criterion for the preservation of simple zeros along the trajectories $U(\sigma, t) = 0$.
\end{itemize}

To ensure complete logical rigor, all new definitions, lemmas, and theorems in this work have been formally verified in the \textbf{Lean~4} interactive theorem prover (\textbf{Mathlib} library)~\cite{Moura2021, Mathlib2020}; a detailed correspondence table is provided in Section~\ref{app:lean}.

\section{Special Gram Intervals and Global Bijection of Zeros}
\label{sec:special_gram_intervals}

\begin{definition}[Special Gram intervals]
\label{def:gram_special}
Let $\{t_k\}_{k \ge 0}$ be the sequence of Gram points ($\theta(t_k) = (k-1)\pi$). A \emph{special Gram interval} of length $\ell \in \mathbb{N}$ ($\ell \ge 1$) starting at $t_{r-1}$ ($r \ge 1$) is the half-open interval
\[
    \mathcal{G}_r^{(\ell)} = (t_{r-1}, t_{r+\ell-1}],
\]
which is the union of $\ell$ consecutive elementary Gram intervals $G_k = (t_{k-1}, t_k]$ ($k = r, \dots, r+\ell-1$) and satisfies the boundary condition
\[
    \arg \zeta\!\left(\tfrac{1}{2} + it_{r-1}+0\right) = \arg \zeta\!\left(\tfrac{1}{2} + it_{r+\ell-1}+0\right) = 0,
\]
where $\arg \zeta\!\left(\tfrac{1}{2} + iu + 0\right) = \lim\limits_{v \to u^+} \arg \zeta\!\left(\tfrac{1}{2} + iv\right)$.
\end{definition}

\begin{lemma}[Number of nontrivial zeros in a special Gram interval]
\label{lem:zeros_count}
If $\mathcal{G}_r^{(\ell)} = (t_{r-1}, t_{r+\ell-1}]$ is a special Gram interval ($r \ge 1$, $\ell \ge 1$), then the number of nontrivial zeros of the Riemann zeta function (counted with multiplicity) in $\mathcal{G}_r^{(\ell)}$ is equal to $\ell$:
\[
    \Delta N = N(t_{r+\ell-1} + 0) - N(t_{r-1} + 0) = \ell.
\]
\end{lemma}

\begin{proof}
By the Riemann--von Mangoldt formula for the zero-counting function $N(T)$ in right-hand limits as $T \to u^+$, we have
\[
    N(u + 0) = \frac{1}{\pi}\theta(u) + 1 + S(u + 0), \qquad S(u + 0) = \frac{1}{\pi}\arg \zeta\!\left(\tfrac{1}{2} + iu + 0\right).
\]
Substituting $u = t_{r+\ell-1}$ and $u = t_{r-1}$ and using $\theta(t_j) = (j-1)\pi$ (for $j \ge 0$) together with $S(t_{r+\ell-1} + 0) = S(t_{r-1} + 0) = 0$, we obtain
\[
    N(t_{r+\ell-1} + 0) - N(t_{r-1} + 0) = \frac{(r + \ell - 1)\pi - (r - 1)\pi}{\pi} + (0 - 0) = \ell. \qedhere
\]
\end{proof}

\begin{lemma}[Additivity of special Gram intervals]
\label{lem:additivity}
Let $\mathcal{G}_{r}^{(k)} = (t_{r-1}, t_{r+k-1}]$ and $\mathcal{G}_{r+k}^{(m)} = (t_{r+k-1}, t_{r+k+m-1}]$ be two special Gram intervals ($r \ge 1$, $k, m \ge 1$). Then their union
\[
  \mathcal{G}_{r}^{(k)} \cup \mathcal{G}_{r+k}^{(m)} = (t_{r-1}, t_{r+k+m-1}]
\]
is a special Gram interval $\mathcal{G}_{r}^{(k+m)}$, and the number of nontrivial zeros in it equals
\[
  \Delta N = k + m.
\]
\end{lemma}

\begin{proof}
The half-open intervals $(t_{r-1},t_{r+k-1}]$ and $(t_{r+k-1},t_{r+k+m-1}]$ form a \emph{partition} of $(t_{r-1},t_{r+k+m-1}]$, since they abut at the common boundary point~$t_{r+k-1}$ and the Gram points increase monotonically ($t_{r-1} \le t_{r+k-1} \le t_{r+k+m-1}$).
By Definition~\ref{def:gram_special}, at the boundary points $t_j$ ($j \in \{r-1, r+k-1, r+k+m-1\}$) of $\mathcal{G}_{r}^{(k)}$ and $\mathcal{G}_{r+k}^{(m)}$ we have $\arg\zeta(\tfrac12+it_j+0) = 0$. Consequently, at the endpoints of $(t_{r-1}, t_{r+k+m-1}]$ we also have $\arg\zeta(\tfrac12+it_{r-1}+0) = \arg\zeta(\tfrac12+it_{r+k+m-1}+0) = 0$, so $(t_{r-1}, t_{r+k+m-1}]$ is by Definition~\ref{def:gram_special} a special Gram interval $\mathcal{G}_{r}^{(k+m)}$.

Applying Lemma~\ref{lem:zeros_count} to $\mathcal{G}_{r}^{(k+m)}$ immediately yields
\[
  \Delta N = k + m. \qedhere
\]
\end{proof}

\begin{remark}[Justification of the initial point $t_0$]
\label{note:initial_point}
According to the Riemann--von Mangoldt formula and Gram's law for the initial Gram points, as long as Gram's law holds, the argument increment of the zeta function at the boundaries of the corresponding intervals vanishes. In particular, this guarantees that $t_0$ is a boundary point of a special Gram interval, since $\arg\zeta\bigl(\tfrac{1}{2}+it_0+0\bigr)=0$.

Therefore, in the subsequent lemmas we may take $t_0$ as the starting point for partitioning the positive half-line into special Gram intervals without loss of generality.
\end{remark}

\begin{lemma}[Infinitely many special Gram intervals]
\label{lem:infinite}
There exist infinitely many special Gram intervals on the half-line $t \ge t_0$.
\end{lemma}

\begin{proof}
By Selberg's theorem (Proposition~\ref{prop:selberg_sign_change_interval}), the argument increment of the zeta function changes sign infinitely often for $t > 0$, and hence also for $t \ge t_0$.

By the property of $S(t)$ at sign changes (Lemma~\ref{lem:S_at_gram_integer}), each sign change occurs at a Gram point $t_k$ where $\arg\zeta(\tfrac12+it_k+0)=0$. Hence one can select infinitely many pairs $\{t_{r-1}, t_{r+\ell-1}\}$ satisfying
\[
  \arg\zeta\Bigl(\tfrac12+it_{r-1}+0\Bigr) = \arg\zeta\Bigl(\tfrac12+it_{r+\ell-1}+0\Bigr) = 0.
\]
By Definition~\ref{def:gram_special}, each such pair defines a special Gram interval $\mathcal{G}_{r}^{(\ell)}=(t_{r-1}, t_{r+\ell-1}]$.

Thus, there exist infinitely many special Gram intervals on the half-line $t \ge t_0$. \qedhere
\end{proof}

\begin{definition}[Enumeration of sign-change points — contracting map]
\label{def:sign_change_numbering}
Let $t_0$ be the initial zero-argument Gram point. Consider the subset of Gram points $t > t_0$ at which $\arg\zeta(\tfrac12+it+0)$ changes sign. Since the set of all Gram points is countable and strictly increasing (Definition~\ref{def:gram_point}), any subset of it (in particular, the sign-change points) is also countable. Thus these points can be arranged in strictly increasing order and enumerated as
\[
  t_0 < t_1 < t_2 < \dots < t_{r-1} < t_{r + s_1 - 1} < t_{r + s_1 + s_2 - 1} < \dots < t_{r + S_q - 1}, \dots
\]
where $S_q = \sum_{i=1}^{q} s_i$, $q \ge 1$ ($S_0 = 0$), and the positive integers $s_i \ge 1$ denote the number of elementary Gram intervals between consecutive sign-change points. By definition of $s_i$, no sign-change point is omitted.

If $G_r$ is the first elementary Gram interval where Gram's law fails (Remark~\ref{rem:gram_history}), then every subsequent special Gram interval $\mathcal{G}_{r+S_{q-1}}^{(s_q)} = (t_{r+S_{q-1}-1}, t_{r+S_q-1}]$ has index $q$, starts with the elementary interval $G_{r+S_{q-1}}$, and has length
\[
  s_q = S_q - S_{q-1}.
\]
This defines a contracting map from the set of elementary Gram intervals $\{G_k\}_{k \ge 1}$ onto the family of special Gram intervals $\{\mathcal{G}_k^{(1)}\}_{k=1}^{r-1} \cup \{\mathcal{G}_{r+S_{q-1}}^{(s_q)}\}_{q \ge 1}$.
\end{definition}

\begin{lemma}[Partition of the half-line]
\label{lem:covering}
The special Gram intervals \emph{partition} the half-line $(t_0, \infty)$.
\end{lemma}

\begin{proof}
Let $G_r$ be the first Gram interval where Gram's law fails (Remark~\ref{rem:gram_history}); then the Gram point $t_{r-1}$ partitions $(t_0, \infty)$ into two parts.

On the first part, by the Riemann--von Mangoldt formula (Proposition~\ref{prop:N_T_riemann_von_mangoldt}) and Definition~\ref{def:gram_special}, the elementary Gram intervals coincide with special Gram intervals $G_k = \mathcal{G}_k^{(1)}$, so by Definition~\ref{def:gram_interval} they partition the first segment:
\[
  \bigcup_{k=1}^{r-1} (t_{k-1}, t_k] = (t_0, t_{r-1}].
\]

On the second part, Gram's law fails infinitely often (Remark~\ref{rem:gram_history}); by Selberg's theorem (Proposition~\ref{prop:selberg_sign_change_interval}) and Definition~\ref{def:sign_change_numbering}, there exists a strictly increasing sequence of Gram points at which $\arg\zeta(\tfrac12+it+0)$ changes sign:
\[
  t_{r-1} < t_{r + s_1 - 1} < t_{r + s_1 + s_2 - 1} < \dots < t_{r + S_q - 1}, \dots
\]
where $S_q = \sum_{i=1}^{q} s_i$, $q \ge 1$, and $s_i \ge 1$ count the elementary Gram intervals between consecutive sign changes.

Consequently, by Definition~\ref{def:gram_special}, the countable family of special Gram intervals $\{\mathcal{G}_{r+S_{q-1}}^{(s_q)}\}_{q \ge 1}$ partitions the second segment:
\[
  \bigcup_{q=1}^{\infty} \mathcal{G}_{r+S_{q-1}}^{(s_q)} = (t_{r-1}, \infty).
\]

Since $(t_0, t_{r-1}] \cup (t_{r-1}, \infty) = (t_0, \infty)$ and the two segments are disjoint, the countable family $\{\mathcal{G}_k^{(1)}\}_{k=1}^{r-1} \cup \{\mathcal{G}_{r+S_{q-1}}^{(s_q)}\}_{q \ge 1}$ partitions $(t_0, \infty)$. \qedhere
\end{proof}

\begin{definition}[Enumeration of counted zero ordinates — stretching map]
\label{def:M_and_ek_gamma_distinct}
Let $\{\mu_n\}_{n \ge 1}$ be the sequence of distinct ordinates of nontrivial zeros of the zeta function in the critical strip, arranged in strictly increasing order without multiplicity:
\[
0 < \mu_1 < \mu_2 < \dots.
\]

For each $n \ge 1$, denote by $m(n) \ge 1$ the multiplicity of the zero at $\mu_n$. By the jump property of $S(t)$ (Proposition~\ref{prop:S_t_jump_at_zeros}), the jump size at $\mu_n$ equals the multiplicity:
\[
m(n) = S(\mu_n + 0) - S(\mu_n - 0).
\]

Set
\[
s_j^{(n)} = S(\mu_n - 0) + j, \quad j = 1, \dots, m(n),
\]
so that each $s_j^{(n)}$ corresponds to a unit increment of $S(t)$ at $\mu_n$.

Define the sequence of \emph{counted zero ordinates} $\{\gamma_k\}_{k \ge 1}$ in the critical strip, where each $\gamma_k$ corresponds to a pair $(n, j)$ and equals $\mu_n$.

We now define the \emph{stretching map} $M$, which assigns to each pair of indices $(n,j)$ ($n \ge 1$, $1 \le j \le m(n)$) the global ordinal index of the counted zero ordinate:
\[
M(n,j) = M_{n-1} + j,
\quad\text{where}\quad
M_{n-1} = \sum_{i=1}^{n-1} m(i) \quad (M_0 = 0).
\]
Here $M_{n-1}$ is the total number of counted ordinates at all preceding points $\mu_1,\dots,\mu_{n-1}$, and $j$ is the local index within the zero at $\mu_n$.
\end{definition}

Thus, accounting for multiplicities, the map~$M$ generates a nondecreasing, strictly index-ordered sequence of counted zero ordinates~$\{\gamma_k\}_{k \ge 1}$ in the critical strip.

\smallskip
\textit{Example.} Suppose $\mu_1 < \mu_2 < \mu_3$ are three distinct zero ordinates with multiplicities $m(1)=2$, $m(2)=1$, and $m(3)=3$. Then:
\begin{alignat*}{3}
  M(1,1) &= 1, &\quad M(1,2) &= 2, \\
  M(2,1) &= 3, & & \\
  M(3,1) &= 4, &\quad M(3,2) &= 5, &\quad M(3,3) &= 6.
\end{alignat*}
That is, $\gamma_1,\gamma_2$ correspond to $\mu_1$; $\gamma_3$ corresponds to $\mu_2$; and $\gamma_4,\gamma_5,\gamma_6$ correspond to $\mu_3$. Hence
\[
\{(\mu_1,m(1)),(\mu_2,m(2)),(\mu_3,m(3))\} \mapsto \{\gamma_1,\gamma_2,\gamma_3,\gamma_4,\gamma_5,\gamma_6\},
\qquad
\gamma_1=\gamma_2<\gamma_3<\gamma_4=\gamma_5=\gamma_6.
\]

\begin{lemma}[Bijectivity of the stretching map $M$]
\label{lem:M_bijection_gamma_distinct}
For any strictly increasing sequence of distinct zero ordinates $\{\mu_n\}_{n\ge 1}$ in the critical strip and any multiplicities $m(n) \ge 1$, the map $M$ defined in~\ref{def:M_and_ek_gamma_distinct} is a bijection between the set of pairs $(n,j)$ ($n \ge 1$, $j = 1,\dots,m(n)$) and the index set $\{k \in \mathbb{N} : k \ge 1\}$ of the counted zero ordinates $\{\gamma_k\}_{k \ge 1}$.
\end{lemma}

\begin{proof}
By construction, for each $n\ge 1$ the values $M(n,j)$ for $j=1,\dots,m(n)$ fill the integer block $[M_{n-1}+1, M_n]$, where $M_n = \sum_{i=1}^n m(i)$.

\textit{Injectivity.} Suppose $M(n_1, j_1) = M(n_2, j_2)$. Since $m(i) \ge 1$, $\{M_n\}$ is strictly increasing, so the integer intervals $[M_{n_1-1}+1, M_{n_1}]$ and $[M_{n_2-1}+1, M_{n_2}]$ are disjoint for $n_1 \ne n_2$. Hence $n_1 = n_2$, which yields $M_{n_1-1} + j_1 = M_{n_1-1} + j_2$, i.e., $j_1 = j_2$.

\textit{Surjectivity.} Since $m(i) \ge 1$, the sequence $M_n = \sum_{i=1}^n m(i)$ increases strictly and without bound ($M_n \ge n$). Thus for any $k \ge 1$ there exists a unique index $n \ge 1$ such that $M_{n-1} < k \le M_n$. Setting $j = k - M_{n-1}$, we have $1 \le j \le m(n)$ and $M(n,j) = M_{n-1} + (k - M_{n-1}) = k$.

Therefore, $M$ establishes a bijection between the pairs $(n,j)$ and the global indices $\{k \in \mathbb{N} : k \ge 1\}$. \qedhere
\end{proof}

\begin{lemma}[Local bijection on a special Gram interval]
\label{lem:local_bij_on_special}
For all $\mu_n, t_k \in \mathcal{G}_r^{(\ell)} = (t_{r-1}, t_{r+\ell-1}]$, there exists a local bijection between the counted zero ordinates $\{\gamma_m\}$ corresponding (with multiplicity, Definition~\ref{def:M_and_ek_gamma_distinct}) to $\mu_n \in \mathcal{G}_r^{(\ell)}$ and the Gram points $\{t_k\}_{k=r}^{r+\ell-1}$ given by
\[
  \varphi\bigl(\gamma^{(j)}\bigr) = t_{r+j-1}, \quad j = 1, 2, \dots, \ell,
\]
where $\gamma^{(j)}$ denotes the local enumeration of the counted ordinates $\gamma_m$ inside $\mathcal{G}_r^{(\ell)}$.
\end{lemma}

\begin{proof}
By Definition~\ref{def:gram_special}, $\mathcal{G}_r^{(\ell)} = (t_{r-1}, t_{r+\ell-1}]$ contains $\ell$ Gram points $t_k$, $k = r, \dots, r+\ell-1$. By Lemma~\ref{lem:zeros_count}, it also contains exactly $\ell$ nontrivial zeros in the critical strip (counted with multiplicity). By Definition~\ref{def:M_and_ek_gamma_distinct}, these zeros form a finite sequence of counted ordinates $\gamma^{(j)}$, $j = 1, \dots, \ell$, ordered by their global indices.

Define $\varphi\bigl(\gamma^{(j)}\bigr) = t_{r+j-1}$ for $j = 1, 2, \dots, \ell$.

\textit{Injectivity.} If $\varphi\bigl(\gamma^{(i)}\bigr) = \varphi\bigl(\gamma^{(j)}\bigr)$, then $t_{r+i-1} = t_{r+j-1}$. Since Gram points are strictly increasing (Definition~\ref{def:gram_point}), we obtain $r+i-1 = r+j-1$, so $i=j$ and $\gamma^{(i)} = \gamma^{(j)}$.

\textit{Surjectivity.} For any $k \in \{r, r+1, \dots, r+\ell-1\}$, set $j = k - r + 1 \in \{1,2,\dots,\ell\}$; then $\varphi\bigl(\gamma^{(j)}\bigr) = t_{r+(k-r+1)-1} = t_k$.

Hence $\varphi$ is a bijection between $\{\gamma^{(j)}\}_{j=1}^{\ell}$ and $\{t_k\}_{k=r}^{r+\ell-1}$. \qedhere
\end{proof}

\begin{theorem}[Index-preserving global bijection between counted zero ordinates and Gram points]
\label{thm:global_bij_with_indices}
For all $\mu_n, t_k \in (t_0,\infty)$, there exists a global bijection $\Phi$ between the sequence of counted zero ordinates $\{\gamma_m\}_{m \ge 1}$ in the critical strip (Definition~\ref{def:M_and_ek_gamma_distinct}, corresponding to $\mu_n > t_0$) and the sequence of Gram points $\{t_k\}_{k \ge 1}$ that preserves indices:
\[
  \Phi(\gamma_m) = t_m
  \quad \text{for all } m \ge 1.
\]
\end{theorem}

\begin{proof}
Consider an arbitrary counted zero ordinate $\gamma_m$ ($m \ge 1$, Definition~\ref{def:M_and_ek_gamma_distinct}).

By Definition~\ref{def:gram_point}, the sequence of Gram points $\{t_k\}_{k \ge 1}$ is strictly increasing, and by Lemma~\ref{lem:covering}, the special Gram intervals partition the half-line $(t_0, \infty)$.

By Lemma~\ref{lem:zeros_count}, each special Gram interval $\mathcal{G}_r^{(\ell)} = (t_{r-1}, t_{r+\ell-1}]$ contains exactly $\ell$ counted zero ordinates. By additivity of special Gram intervals (Lemma~\ref{lem:additivity}), the total number of counted zero ordinates in all preceding special Gram intervals of the partition from $t_0$ up to $t_{r-1}$ equals
\[
  \sum_{q} \ell_q = r-1.
\]
Hence the condition
\[
  r-1 < m \le r+\ell-1
\]
uniquely identifies the special Gram interval $\mathcal{G}_r^{(\ell)} = (t_{r-1}, t_{r+\ell-1}]$ of the partition to which $\gamma_m$ belongs (its existence and uniqueness follow from Lemma~\ref{lem:covering}). Moreover, the counted ordinates inside $\mathcal{G}_r^{(\ell)}$ have global indices $r, r+1, \dots, r+\ell-1$:
\[
  \gamma_{r+j-1}, \quad j=1,\dots,\ell.
\]

By Lemma~\ref{lem:local_bij_on_special}, within $\mathcal{G}_r^{(\ell)}$ we have the local bijection $\varphi(\gamma^{(j)}) = t_{r+j-1}$ ($j=1,\dots,\ell$), where $\gamma^{(j)} = \gamma_{r+j-1}$. Setting $j = m - r + 1 \in \{1, \dots, \ell\}$, we obtain $\gamma_m = \gamma^{(j)}$ and define
\[
  \Phi(\gamma_m) = \varphi(\gamma^{(m-r+1)}) = t_{r + (m-r+1) - 1} = t_m.
\]

Since the special Gram intervals of the partition are pairwise disjoint and cover $(t_0, \infty)$, and $\varphi$ is a bijection on each interval, the resulting map $\Phi : \{\gamma_m\}_{m \ge 1} \to \{t_k\}_{k \ge 1}$ given by $\Phi(\gamma_m) = t_m$ is well defined for all $m \ge 1$ and is an index-preserving global bijection. \qedhere
\end{proof}

\section{Anchor Points and Regular Transition Structure}
\label{sec:anchor_points}

\begin{definition}[Anchor points and anchor intervals]
\label{def:anchor_points}
Let $\theta(t)$ be the Riemann--Siegel theta function (Definition~\ref{def:theta_function}), and let the Gram points $t_k$ ($k \ge 0$) be defined by $\theta(t_k) = (k - 1)\pi$. The \emph{anchor points} $\bar{t}_k$ ($k = 1, 2, \dots$) are defined as the solutions of the equation
\[
  \theta(\bar{t}_k) = \left(k - \frac{3}{2}\right)\pi, \quad k = 1, 2, \dots
\]
The half-open interval $\bar{G}_k = (\bar{t}_k, \bar{t}_{k+1}]$ ($k \ge 1$) is called the $k$-th \emph{anchor interval}.
\end{definition}

\begin{lemma}[Global bijection between counted zero ordinates and anchor points]
\label{lem:global_bij_anchor}
The sequence of anchor points $\{\bar{t}_k\}_{k \ge 1}$ is strictly increasing on the half-line $(t_0, \infty)$, and there exists an index-preserving global bijection $\bar{\Phi}$ between the sequence of counted zero ordinates $\{\gamma_m\}_{m \ge 1}$ (Definition~\ref{def:M_and_ek_gamma_distinct}) and the sequence of anchor points $\{\bar{t}_k\}_{k \ge 1}$:
\[
  \bar{\Phi}(\gamma_m) = \bar{t}_m \quad \text{for all } m \ge 1.
\]
\end{lemma}

\begin{proof}
Since $\theta(t)$ is strictly increasing for $t > 0$ (Definition~\ref{def:gram_point}), the inequalities
\[
  \theta(t_0) = -\pi < -\frac{\pi}{2} = \theta(\bar{t}_1) < \frac{\pi}{2} = \theta(\bar{t}_2) < \dots < \left(k - \frac{3}{2}\right)\pi = \theta(\bar{t}_k) < \dots
\]
imply $t_0 < \bar{t}_1 < \bar{t}_2 < \dots < \bar{t}_k < \dots$, so the map $k \mapsto \bar{t}_k$ is a strictly increasing bijection from $\{k \in \mathbb{N} : k \ge 1\}$ onto $\{\bar{t}_k\}_{k \ge 1}$.

On the other hand, by Definition~\ref{def:M_and_ek_gamma_distinct} and Lemma~\ref{lem:M_bijection_gamma_distinct}, the counted zero ordinates $\{\gamma_m\}_{m \ge 1}$ are indexed by the same set $\{m \in \mathbb{N} : m \ge 1\}$. Hence $\bar{\Phi}(\gamma_m) = \bar{t}_m$ is well defined for all $m \ge 1$ and is an index-preserving bijection. \qedhere
\end{proof}

Consider a pair of normalized quantities relative to the midpoint of the anchor interval $\bar{G}_k = (\bar{t}_k, \bar{t}_{k+1}]$ ($k \ge 1$):
\begin{equation}
  X_k = \frac{\gamma_k - \bar{t}_k}{\bar{t}_{k+1} - \bar{t}_k} - 0.5,
  \qquad
  Y_k = \frac{\gamma_{k+1} - \bar{t}_{k+1}}{\bar{t}_{k+1} - \bar{t}_k} + 0.5,
  \label{eq:XY}
\end{equation}
where $\gamma_k$ is the $k$-th counted zero ordinate. The lines $x = -0.5$ and $y = 0.5$ partition the $(x, y)$-plane into four disjoint regions corresponding to the states $A_1, A_2, A_3, A_4$:
\begin{itemize}
  \item $A_1$: $x > -0.5$, $y \le 0.5$ ($\gamma_k > \bar{t}_k$, $\gamma_{k+1} \le \bar{t}_{k+1}$) — the left ordinate lies strictly to the right of the left anchor point and the right ordinate lies at or to the left of the right anchor point, so both ordinates lie inside $\bar{G}_k$;
  \item $A_2$: $x \le -0.5$, $y \le 0.5$ ($\gamma_k \le \bar{t}_k$, $\gamma_{k+1} \le \bar{t}_{k+1}$) — both ordinates lie at or to the left of the respective anchor points;
  \item $A_3$: $x > -0.5$, $y > 0.5$ ($\gamma_k > \bar{t}_k$, $\gamma_{k+1} > \bar{t}_{k+1}$) — both ordinates lie strictly to the right of the respective anchor points;
  \item $A_4$: $x \le -0.5$, $y > 0.5$ ($\gamma_k \le \bar{t}_k$, $\gamma_{k+1} > \bar{t}_{k+1}$) — the left ordinate lies at or to the left of $\bar{t}_k$ and the right ordinate lies strictly to the right of $\bar{t}_{k+1}$, so both ordinates lie outside $\bar{G}_k$.
\end{itemize}

\begin{figure}[htbp]
\centering
\begin{tikzpicture}[>=Stealth, scale=1.0]
  \tikzset{
    anchorpt/.style={circle, fill=green!60!black, inner sep=1.9pt},
    grampt/.style={diamond, fill=blue!70!black, inner sep=1.9pt},
    zeropt/.style={circle, fill=red!80!black, inner sep=2.2pt}
  }

  \foreach \y/\lbl/\gOne/\gTwo in {
    3.6/{$A_1$: $\bar{t}_k < \gamma_k \le \gamma_{k+1} \le \bar{t}_{k+1}$}/2.7/3.3,
    2.5/{$A_2$: $\gamma_k \le \bar{t}_k < \gamma_{k+1} \le \bar{t}_{k+1}$}/1.7/3.1,
    1.4/{$A_3$: $\bar{t}_k < \gamma_k \le \bar{t}_{k+1} < \gamma_{k+1}$}/2.9/4.3,
    0.3/{$A_4$: $\gamma_k \le \bar{t}_k < t_k < \bar{t}_{k+1} < \gamma_{k+1}$}/1.6/4.4
  }{
    \draw[thick, gray!70] (1.0, \y) -- (5.0, \y);
    \node[anchorpt] at (2.2, \y) {};
    \node[anchorpt] at (3.8, \y) {};
    \node[grampt] at (3.0, \y) {};
    \node[zeropt] at (\gOne, \y) {};
    \node[zeropt] at (\gTwo, \y) {};
    \node[anchor=west, font=\small] at (5.3, \y) {\lbl};
  }
  \node[font=\scriptsize, green!50!black] at (2.2, 4.05) {$\bar{t}_k$};
  \node[font=\scriptsize, blue!70!black] at (3.0, 4.05) {$t_k$};
  \node[font=\scriptsize, green!50!black] at (3.8, 4.05) {$\bar{t}_{k+1}$};
\end{tikzpicture}
\caption{Relative positions of consecutive counted ordinates $\gamma_k, \gamma_{k+1}$ (red circles) with respect to the anchor points $\bar{t}_k, \bar{t}_{k+1}$ (green dots) and the Gram point $t_k$ (blue diamond) in states $A_1$--$A_4$.}
\label{fig:states_positions}
\end{figure}
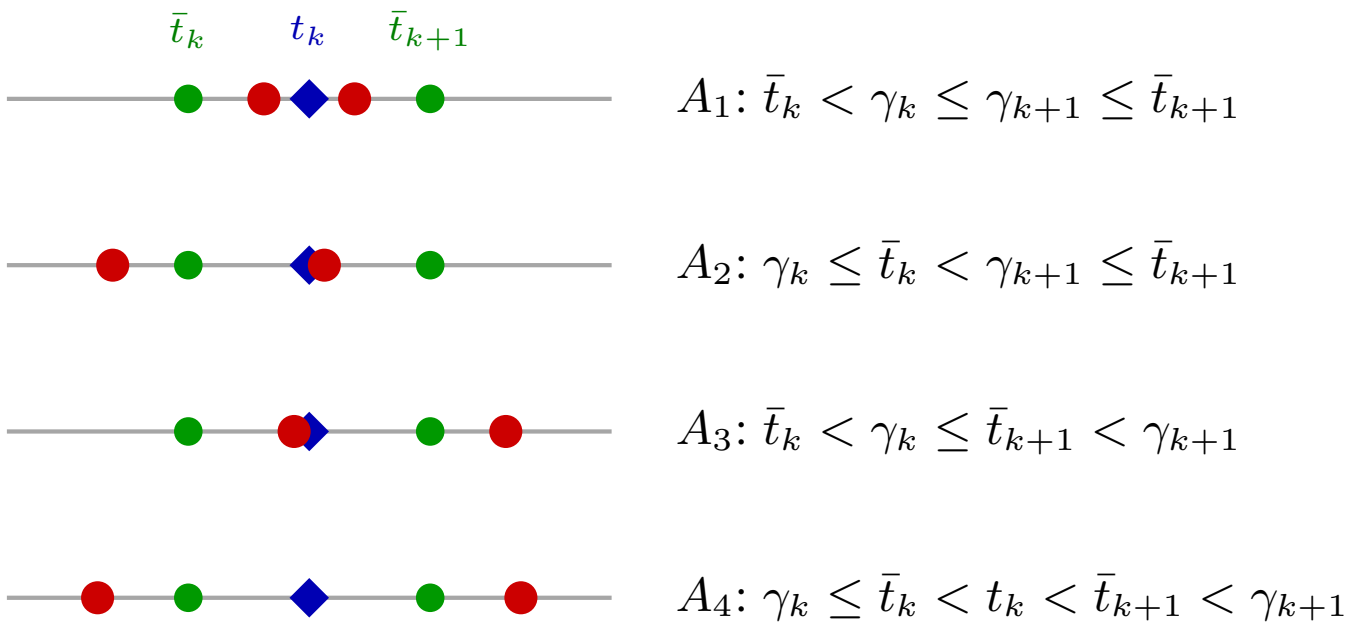

\begin{figure}[htbp]
\centering
\begin{tikzpicture}[>=Stealth, scale=1.25]
  \tikzset{
    crosshatch/.style 2 args={
      postaction={pattern={Hatch[angle=30, distance=7pt, line width=0.45pt]}, pattern color=#1},
      postaction={pattern={Hatch[angle=-60, distance=7pt, line width=0.45pt]}, pattern color=#1}
    }
  }

  \fill[blue!12] (-2.6, 1.0) rectangle (-1.0, 2.6);
  \fill[yellow!22] (-2.6, -2.6) -- (-1.0, -1.0) -- (-1.0, 1.0) -- (-2.6, 1.0) -- cycle;
  \fill[green!14] (-1.0, 1.0) -- (1.0, 1.0) -- (2.6, 2.6) -- (-1.0, 2.6) -- cycle;
  \fill[red!16] (-1.0, -1.0) -- (1.0, 1.0) -- (-1.0, 1.0) -- cycle;

  \fill[yellow!22, crosshatch={orange!65!black}{}] (-2.6, -2.6) -- (-1.0, -2.6) -- (-1.0, -1.0) -- cycle;
  \fill[red!16, crosshatch={red!60!black}{}] (-1.0, -2.6) -- (2.6, -2.6) -- (2.6, 1.0) -- (1.0, 1.0) -- (-1.0, -1.0) -- cycle;
  \fill[green!14, crosshatch={green!55!black}{}] (1.0, 1.0) -- (2.6, 1.0) -- (2.6, 2.6) -- cycle;

  \draw[thick, blue!65!black] (-2.6, 1.0) -- (2.6, 1.0);
  \draw[thick, blue!65!black] (-1.0, -2.6) -- (-1.0, 2.6);
  \draw[very thick, black] (-2.6, -2.6) -- (2.6, 2.6) node[right, font=\scriptsize] {$y = x$};

  \draw[->, thick] (-2.8, 0) -- (2.8, 0) node[right, font=\small] {$x$};
  \draw[->, thick] (0, -2.7) -- (0, 2.8) node[above, font=\small] {$y$};

  \node[font=\scriptsize, below right] at (0, 0) {$0$};
  \node[font=\scriptsize, below left] at (-1.0, 0) {$-\frac{1}{2}$};
  \node[font=\scriptsize, below] at (1.0, 0) {$\frac{1}{2}$};
  \node[font=\scriptsize, left] at (0, -1.0) {$-\frac{1}{2}$};
  \node[font=\scriptsize, above left] at (0, 1.0) {$\frac{1}{2}$};

  \node[font=\bfseries\small, red!75!black] at (-0.35, 0.45) {$A_1$};
  \node[font=\bfseries\small, orange!80!black] at (-1.8, -0.35) {$A_2$};
  \node[font=\bfseries\small, green!50!black] at (0.35, 1.8) {$A_3$};
  \node[font=\bfseries\small, blue!75!black] at (-1.8, 1.8) {$A_4$};

  \node[font=\scriptsize, fill=white, inner sep=2.5pt, rounded corners=2pt, draw=gray!50] at (1.15, -1.35) {region $y < x$ is empty};
\end{tikzpicture}
\caption{Partition of the $(x,y)$-plane of normalized coordinates $X_k = \frac{\gamma_k - \bar{t}_k}{\bar{t}_{k+1} - \bar{t}_k} - \frac{1}{2}$ and $Y_k = \frac{\gamma_{k+1} - \bar{t}_{k+1}}{\bar{t}_{k+1} - \bar{t}_k} + \frac{1}{2}$ by the lines $x = -\frac{1}{2}$ and $y = \frac{1}{2}$ into the state quadrants $A_1$--$A_4$ (the cross-hatched half-plane $y < x$ is unattainable due to the ordering $\gamma_k \le \gamma_{k+1}$).}
\label{fig:probability_plane}
\end{figure}
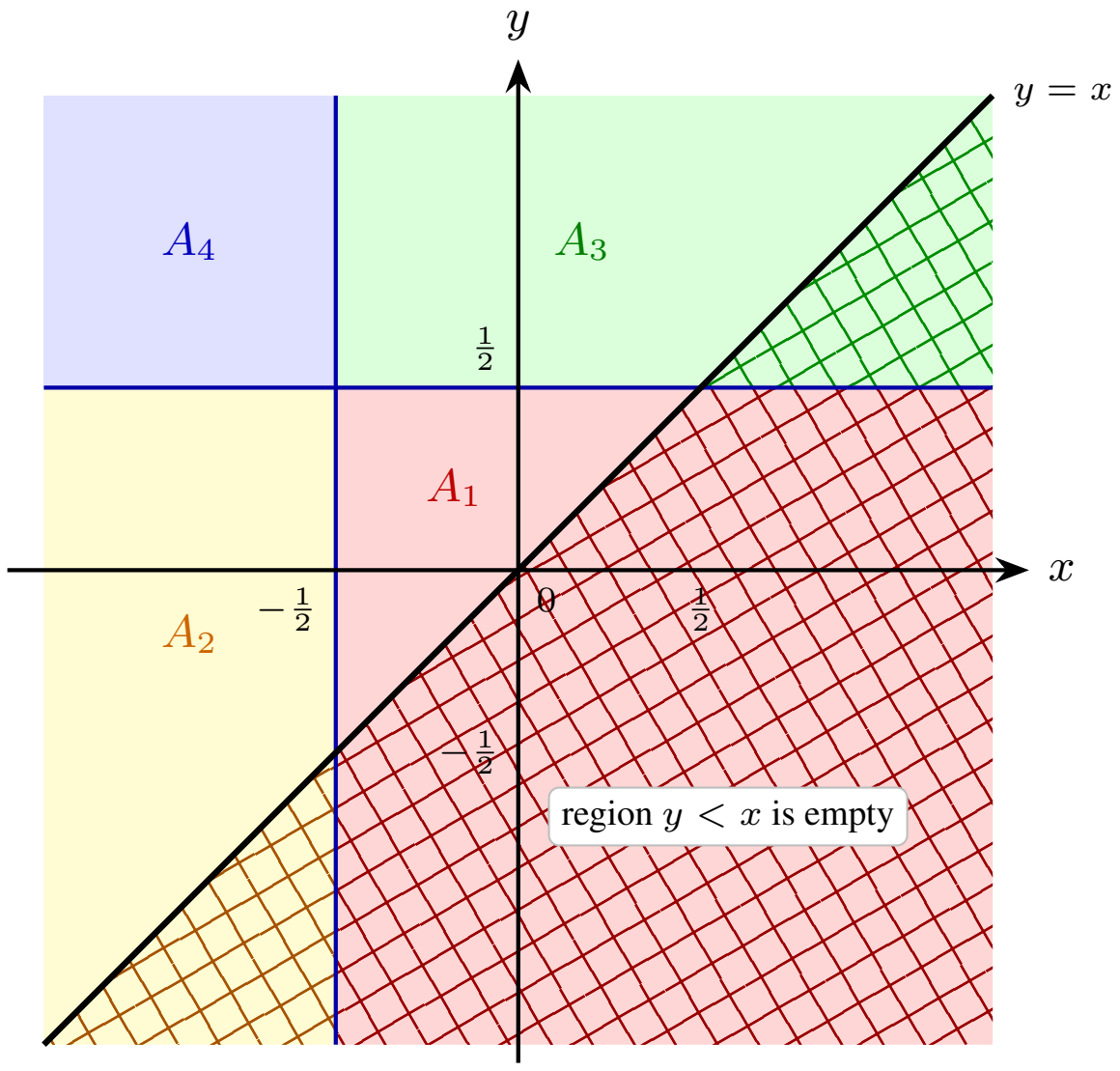

\begin{lemma}[Transition rules between states $A_1, A_2, A_3, A_4$]
\label{lem:state_transitions}
In the sequence of pairs of counted zero ordinates $\{(\gamma_k, \gamma_{k+1})\}_{k \ge 1}$, only the following one-step transitions between states are admissible:
\[
  A_1 \to \{A_2, A_4\}, \quad
  A_2 \to \{A_2, A_4\}, \quad
  A_3 \to \{A_1, A_3\}, \quad
  A_4 \to \{A_1, A_3\}.
\]
In particular, states $A_1$ and $A_4$ strictly alternate, and any chain of consecutive states has the regular structure
\[
  A_4 \; (A_3^{*}) \; A_1 \; (A_2^{*}) \; A_4 \; (A_3^{*}) \; A_1 \; (A_2^{*}) \; A_4 \dots,
\]
where $A_3^{*}$ and $A_2^{*}$ denote an arbitrary (possibly zero) number of repetitions of states $A_3$ and $A_2$, respectively. A transition between $A_4$ and $A_1$ may occur directly, whereas passing from $A_3$ to $A_2$ necessarily passes through $A_1$, and passing from $A_2$ to $A_3$ necessarily passes through $A_4$.
\end{lemma}

\begin{proof}
Adjacent steps $k$ and $k+1$ share the common ordinate $\gamma_{k+1}$ and the common boundary $\bar{t}_{k+1}$ of the anchor intervals $(\bar{t}_k, \bar{t}_{k+1}]$ and $(\bar{t}_{k+1}, \bar{t}_{k+2}]$.

1. If step $k$ is in state $A_1$ or $A_2$, then $Y_k \le 0.5$, which is equivalent to $\gamma_{k+1} \le \bar{t}_{k+1}$. At step $k+1$, this same inequality means $X_{k+1} \le -0.5$, so only states $A_2$ and $A_4$ are admissible.

2. If step $k$ is in state $A_3$ or $A_4$, then $Y_k > 0.5$, which is equivalent to $\gamma_{k+1} > \bar{t}_{k+1}$. At step $k+1$, this means $X_{k+1} > -0.5$, so only states $A_1$ and $A_3$ are admissible.

It follows directly from this transition graph that exiting $\{A_1, A_3\}$ into $\{A_2, A_4\}$ is possible only from $A_1$, while returning from $\{A_2, A_4\}$ to $\{A_1, A_3\}$ is possible only from $A_4$, which establishes the stated regular grammar of state sequences. \qedhere
\end{proof}

\begin{figure}[htbp]
\centering
\begin{tikzpicture}[>=Stealth, scale=1.0]
  \tikzset{
    statebox/.style={draw, rounded corners=3pt, minimum width=1.15cm, minimum height=0.68cm, font=\small\bfseries}
  }

  \node[statebox, fill=blue!8] (A4L) at (1.5, 0) {$A_4$};
  \node[statebox, fill=yellow!15] (A3) at (3.7, 0) {$A_3$};
  \node[statebox, fill=red!12] (A1) at (5.9, 0) {$A_1$};
  \node[statebox, fill=yellow!15] (A2) at (8.1, 0) {$A_2$};
  \node[statebox, fill=blue!8] (A4R) at (10.3, 0) {$A_4$};

  \draw[->, thick] (A4L) -- (A3);
  \draw[->, thick] (A3) -- (A1);
  \draw[->, thick] (A1) -- (A2);
  \draw[->, thick] (A2) -- (A4R);
  \draw[->, thick, bend right=28] (A4L) to (A1);
  \draw[->, thick, bend right=28] (A1) to (A4R);
  \draw[->, thick, loop above] (A3) to (A3);
  \draw[->, thick, loop above] (A2) to (A2);
\end{tikzpicture}
\caption{Graph of admissible one-step transitions between states and the regular chain $A_4\,(A_3^*)\,A_1\,(A_2^*)\,A_4$ generating a special anchor Gram interval $\bar{\mathcal{G}}_{k+1}^{(m)}$.}
\label{fig:states_graph}
\end{figure}
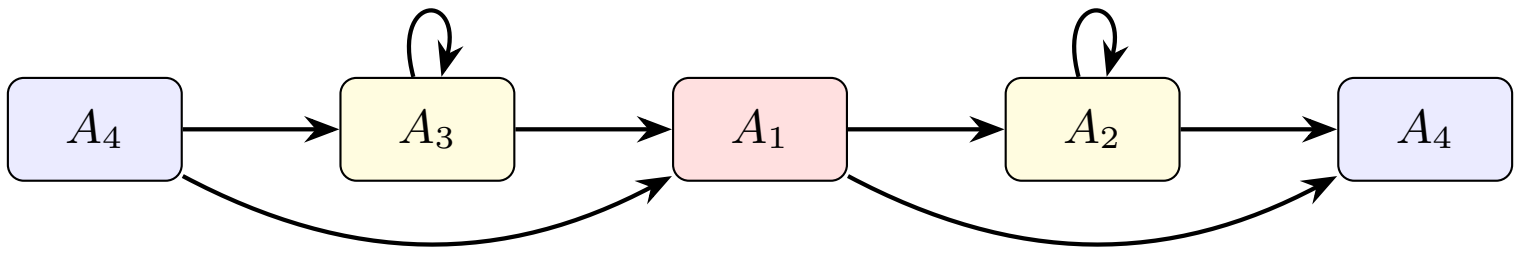

\begin{lemma}[Connection between the pattern $A_4 \; (A_3^*) \; A_1 \; (A_2^*) \; A_4$ and special Gram intervals]
\label{lem:A4_special_gram}
Let the Gram points $t_k$ ($k \ge 0$) be defined by $\theta(t_k) = (k - 1)\pi$, and let the anchor points $\bar{t}_k$ ($k \ge 1$) be defined by $\theta(\bar{t}_k) = (k - \tfrac{3}{2})\pi$. Then:
\begin{enumerate}
  \item Each anchor interval $\bar{G}_k = (\bar{t}_k, \bar{t}_{k+1}]$ ($k \ge 1$) contains a unique Gram point $t_k$ ($\bar{t}_k < t_k < \bar{t}_{k+1}$).
  \item If a segment of the state sequence at steps $k, k+1, \dots, k+m$ ($k \ge 1$, $m \ge 1$) begins and ends in state $A_4$ (pattern $A_4 \; (A_3^*) \; A_1 \; (A_2^*) \; A_4$), then the half-open interval $(t_k, t_{k+m}]$ is a special Gram interval $\mathcal{G}_{k+1}^{(m)}$, and the number of nontrivial zeros (counted with multiplicity) in it equals $m$.
\end{enumerate}
\end{lemma}

\begin{proof}
1. Since $\theta(t)$ is strictly increasing for $t > 0$ (Definition~\ref{def:gram_point}), the inequalities $(k - \tfrac{3}{2})\pi < (k - 1)\pi < (k - \tfrac{1}{2})\pi$ yield $\bar{t}_k < t_k < \bar{t}_{k+1}$, so $t_k \in \bar{G}_k$, whereas $t_{k-1} < \bar{t}_k$ and $t_{k+1} > \bar{t}_{k+1}$.

2. State $A_4$ at step $k$ means $\gamma_k \le \bar{t}_k$ and $\gamma_{k+1} > \bar{t}_{k+1}$. Combined with $\bar{t}_k < t_k < \bar{t}_{k+1}$, this gives $\gamma_k < t_k < \gamma_{k+1}$, so the number of zeros in $(0, t_k]$ is $N(t_k + 0) = k$. Substituting $\theta(t_k) = (k - 1)\pi$ into the Riemann--von Mangoldt formula (Proposition~\ref{prop:N_T_riemann_von_mangoldt}), we find
\[
  k = N(t_k + 0) = \frac{(k - 1)\pi}{\pi} + 1 + S(t_k + 0) = k + S(t_k + 0),
\]
whence $S(t_k + 0) = 0$, i.e., $\arg\zeta(\tfrac{1}{2} + it_k + 0) = 0$.

Similarly, state $A_4$ at step $k+m$ gives $\gamma_{k+m} < t_{k+m} < \gamma_{k+m+1}$, whence $N(t_{k+m} + 0) = k + m$ and $S(t_{k+m} + 0) = 0$, i.e., $\arg\zeta(\tfrac{1}{2} + it_{k+m} + 0) = 0$. By Definition~\ref{def:gram_special}, $(t_k, t_{k+m}] = (t_{(k+1)-1}, t_{(k+1)+m-1}]$ is a special Gram interval $\mathcal{G}_{k+1}^{(m)}$, and by Lemma~\ref{lem:zeros_count} the number of nontrivial zeros in it equals $m$. \qedhere
\end{proof}

Thus, regular state chains on anchor points single out among all special Gram intervals a subclass with a fixed internal transition structure. This motivates the following definition.

\begin{definition}[Special anchor Gram interval]
\label{def:special_anchor_gram}
The half-open interval $\bar{\mathcal{G}}_{k+1}^{(m)} = (t_k, t_{k+m}]$ ($k \ge 1$, $m \ge 1$) generated by a segment of the state sequence of the form
\[
  A_4 \; (A_3^{*}) \; A_1 \; (A_2^{*}) \; A_4
\]
at steps $k, k+1, \dots, k+m$ (Lemma~\ref{lem:A4_special_gram}) is called a \emph{special anchor Gram interval} of length $m$.
\end{definition}

\section{Geometry of Level Curves and Zero Trajectories in the Critical Strip}
\label{sec:level_lines}

In the preceding sections, we constructed a discrete combinatorial framework for the distribution of nontrivial zeros on the critical line $\operatorname{Re}(s) = \tfrac{1}{2}$ based on Gram points $t_k$, anchor points $\bar{t}_k$, and special anchor Gram intervals $\bar{\mathcal{G}}_{k+1}^{(m)}$. To investigate the mechanism of zero formation, we embed this one-dimensional structure into the real $(\sigma, t)$-plane ($s = \sigma + it$) via real level-set analysis.

In the upper half-plane $t > 0$, consider the complex-valued function
\begin{equation}
  W(\sigma, t) = \zeta(\sigma + it)\, e^{i\theta(t)} = U(\sigma, t) + i V(\sigma, t),
  \label{eq:W_def}
\end{equation}
where $\theta(t)$ is the Riemann--Siegel theta function (Definition~\ref{def:theta_function}), and
\[
  U(\sigma, t) = \operatorname{Re}\bigl(\zeta(\sigma + it)\, e^{i\theta(t)}\bigr),
  \qquad
  V(\sigma, t) = \operatorname{Im}\bigl(\zeta(\sigma + it)\, e^{i\theta(t)}\bigr)
\]
are smooth real-valued functions of the two real variables $\sigma$ and $t$ (for $\sigma + it \ne 1$).

Representation~\eqref{eq:W_def} immediately reveals the dual geometric role of Gram points and anchor points:
\begin{enumerate}
  \item \textbf{Geometric characterization of zeros.} Since $|e^{i\theta(t)}| = 1$, the condition $\zeta(\sigma + it) = 0$ is equivalent to the simultaneous vanishing of both real components:
  \[
    U(\sigma, t) = 0 \quad \text{and} \quad V(\sigma, t) = 0.
  \]
  Thus, nontrivial zeros of the zeta function correspond to intersections of the zero level curves $U(\sigma, t) = 0$ and $V(\sigma, t) = 0$ (the zero trajectories of the real and imaginary parts of $W$).

  \item \textbf{Role of the critical line and symmetry.} On the critical line $\sigma = \tfrac{1}{2}$, the function $W(\tfrac{1}{2}, t) = Z(t)$ coincides with the real Hardy $Z$-function, so $V(\tfrac{1}{2}, t) \equiv 0$. As follows from the functional equation, the zero level sets $U(\sigma, t) = 0$ and $V(\sigma, t) = 0$ are strictly symmetric with respect to the line $\sigma = \tfrac{1}{2}$, with the critical line itself forming a trivial branch of $V(\sigma, t) = 0$.

  \item \textbf{Asymptotics as $\sigma \to +\infty$ and relation to $t_k, \bar{t}_k$.} As $\sigma \to +\infty$, the expansion $\zeta(\sigma + it) = 1 + O(2^{-\sigma})$ yields
  \[
    W(\sigma, t) = e^{i\theta(t)} + O(2^{-\sigma}) = \cos\theta(t) + i\sin\theta(t) + O(2^{-\sigma}).
  \]
  Consequently, as $\sigma \to +\infty$, the zero level curves $U(\sigma, t) = 0$ ($\cos\theta(t) \to 0$) asymptotically approach the horizontal lines of the \emph{anchor points} $t = \bar{t}_k$ ($\theta(\bar{t}_k) = (k - \tfrac{3}{2})\pi$), whereas the zero level curves $V(\sigma, t) = 0$ ($\sin\theta(t) \to 0$) asymptotically approach the horizontal lines of the \emph{Gram points} $t = t_k$ ($\theta(t_k) = (k - 1)\pi$).
\end{enumerate}

Thus, the Gram points $t_k$ and anchor points $\bar{t}_k$ admit a natural two-dimensional interpretation as asymptotic horizontal guides at infinity for the trajectories $V(\sigma, t) = 0$ and $U(\sigma, t) = 0$, respectively, reducing the behavior of zeros in the critical strip to the topology and intersections of these real curves as $\sigma$ decreases from $+\infty$ to $\tfrac{1}{2}$.

\section{Mechanism of Off-Critical Zero Shift}
\label{sec:zero_shift_mechanism}

In this section, we build upon three key facts established above:
\begin{enumerate}
  \item inside a special anchor Gram interval $\bar{\mathcal{G}}_{k+1}^{(m)} = (t_k, t_{k+m}]$, the total number of nontrivial zeros of the zeta function in the critical strip $0 < \sigma < 1$ (counted with multiplicity) is strictly fixed and equal to $m$ (Lemmas~\ref{lem:zeros_count} and~\ref{lem:A4_special_gram});
  \item the zero level curves $U(\sigma, t) = 0$ and $V(\sigma, t) = 0$ of $W(\sigma, t) = \zeta(\sigma + it)e^{i\theta(t)}$ are symmetric with respect to the critical line $\sigma = \tfrac{1}{2}$, and on the critical line itself we have $V(\tfrac{1}{2}, t) \equiv 0$;
  \item as $\sigma \to +\infty$, exactly $m$ branches of the level set $U(\sigma, t) = 0$ (along the horizontal lines of the anchor points $\bar{t}_{k+1}, \dots, \bar{t}_{k+m}$) and $m-1$ interior branches of $V(\sigma, t) = 0$ (along the Gram points $t_{k+1}, \dots, t_{k+m-1}$) enter the strip $t \in (t_k, t_{k+m}]$, while the horizontal boundaries $t = t_k$ and $t = t_{k+m}$ carry asymptotes of $V(\sigma, t) = 0$ as $\sigma \to +\infty$ and satisfy $S(t_k + 0) = S(t_{k+m} + 0) = 0$ on the critical line.
\end{enumerate}

\begin{lemma}[Continuity of local zero trajectories]
\label{lem:implicit_continuity}
In a neighborhood of any point $(\sigma_0, t_0)$ ($t_0 > 0$, $\sigma_0 + it_0 \ne 1$) at which $U(\sigma_0, t_0) = 0$ and the gradient $\nabla U(\sigma_0, t_0) = \bigl(\frac{\partial U}{\partial \sigma}, \frac{\partial U}{\partial t}\bigr) \ne (0, 0)$ (respectively, $V(\sigma_0, t_0) = 0$ and $\nabla V(\sigma_0, t_0) \ne (0, 0)$), the solution set of $U(\sigma, t) = 0$ (respectively, $V(\sigma, t) = 0$) forms a smooth (and hence continuous) local curve, called a \emph{local zero trajectory}.
\end{lemma}

\begin{proof}
The functions $U(\sigma, t)$ and $V(\sigma, t)$ are infinitely differentiable with respect to both real variables away from the pole $s = 1$. Under the nonvanishing gradient condition, the assertion follows directly from the implicit function theorem. \qedhere
\end{proof}

\begin{definition}[Regular trajectory]
\label{def:regular_trajectory}
A local zero trajectory of $U(\sigma, t)$ (or $V(\sigma, t)$) entering the strip $t \in (t_k, t_{k+m}]$ from the region $\sigma \to +\infty$ and intersecting the critical line $\sigma = \tfrac{1}{2}$ is called a \emph{regular trajectory}.
\end{definition}

\begin{lemma}[Formation of a zero on the critical line]
\label{lem:regular_U_zero}
If a regular zero trajectory of $U(\sigma, t)$ intersects the critical line $\sigma = \tfrac{1}{2}$ at some point $(\tfrac{1}{2}, t^*)$, then $s^* = \tfrac{1}{2} + it^*$ is a nontrivial zero of the Riemann zeta function on the critical line.
\end{lemma}

\begin{proof}
Since $V(\tfrac{1}{2}, t) \equiv 0$ for all $t \in \mathbb{R}$, both equations $U(\tfrac{1}{2}, t^*) = 0$ and $V(\tfrac{1}{2}, t^*) = 0$ hold simultaneously at the intersection point $(\tfrac{1}{2}, t^*)$, whence $\zeta(\tfrac{1}{2} + it^*) = W(\tfrac{1}{2}, t^*) e^{-i\theta(t^*)} = 0$. \qedhere
\end{proof}

\begin{lemma}[Prohibition of off-critical crossings of regular trajectories]
\label{lem:no_regular_crossing}
Inside a special anchor Gram interval $\bar{\mathcal{G}}_{k+1}^{(m)}$, regular zero trajectories of $U(\sigma, t)$ and $V(\sigma, t)$ cannot intersect one another off the critical line $\sigma = \tfrac{1}{2}$.
\end{lemma}

\begin{proof}
Suppose toward a contradiction that two regular trajectories $U(\sigma, t) = 0$ and $V(\sigma, t) = 0$ intersect at some point $(\sigma_0, t_0)$ with $\sigma_0 > \tfrac{1}{2}$ and $t_0 \in (t_k, t_{k+m}]$. Then $\zeta(\sigma_0 + it_0) = 0$, and by the symmetry of the level curves with respect to the critical line (equivalently, the functional equation $\xi(s) = \xi(1-s)$), the reflected point $(1 - \sigma_0, t_0)$ with $1 - \sigma_0 < \tfrac{1}{2}$ is also a zero of the zeta function.

At the same time, since all $m$ trajectories of $U(\sigma, t) = 0$ remain regular, each of them intersects the critical line $\sigma = \tfrac{1}{2}$, producing by Lemma~\ref{lem:regular_U_zero} the original $m$ zeros on $\sigma = \tfrac{1}{2}$. In total, the critical strip $0 < \sigma < 1$ with $t \in (t_k, t_{k+m}]$ would contain at least $m + 2$ zeros, contradicting the exact Riemann--von Mangoldt zero count ($\Delta N = m$ on $\bar{\mathcal{G}}_{k+1}^{(m)}$). \qedhere
\end{proof}

\begin{definition}[Loop]
\label{def:loop}
Since the flow of level branches $U(\sigma, t) = 0$ is confined within the strip $t \in (t_k, t_{k+m}]$ by the boundary conditions of a special anchor Gram interval ($S(t_k + 0) = S(t_{k+m} + 0) = 0$), any two local zero trajectories of $U(\sigma, t)$ (or $V(\sigma, t)$) entering from $\sigma \to +\infty$ that fail to reach the critical line $\sigma = \tfrac{1}{2}$ must, by continuity, connect with each other in the half-plane $\sigma > \tfrac{1}{2}$ (while their mirror images connect symmetrically in $\sigma < \tfrac{1}{2}$). Such a pair of branches closed at infinity is called a \emph{loop}.
\end{definition}

\begin{lemma}[Analysis of combinations of loops and regular trajectories]
\label{lem:loop_combinations}
Inside a special anchor Gram interval $\bar{\mathcal{G}}_{k+1}^{(m)}$, the following combinations of regular trajectories and loops are possible:
\begin{enumerate}
  \item \emph{A loop is formed by two $U$-trajectories (with regular $V$-trajectories), or loops are formed simultaneously by two $U$-trajectories and two $V$-trajectories.} In both cases, two $U$-trajectories fail to intersect the critical line (removing two zeros from $\sigma = \tfrac{1}{2}$), while the intersection of the $U$-loop with a regular $V$-trajectory or a $V$-loop at $\sigma_0 > \tfrac{1}{2}$ and the symmetric intersection at $1 - \sigma_0 < \tfrac{1}{2}$ generate a pair of off-critical zeros. The total number of zeros in the strip remains $(m - 2) + 2 = m$.
  \item \emph{A loop is formed solely by two $V$-trajectories, while all $m$ trajectories of $U$ remain regular.} In this case, all $m$ trajectories of $U$ intersect the critical line (yielding $m$ zeros on $\sigma = \tfrac{1}{2}$), so any intersection of the $V$-loop with $U$-trajectories at $\sigma_0 > \tfrac{1}{2}$ would produce two additional zeros ($m + 2$ in total), which is forbidden by the Riemann--von Mangoldt formula.
\end{enumerate}
\end{lemma}

\begin{theorem}[Necessary condition for off-critical zero shift]
\label{thm:necessary_shift_condition}
In order for nontrivial zeros of the Riemann zeta function to shift off the critical line $\sigma = \tfrac{1}{2}$ into the critical strip inside a special anchor Gram interval $\bar{\mathcal{G}}_{k+1}^{(m)}$, it is necessary that at least two local zero trajectories of $U(\sigma, t)$ form a loop (fail to intersect the critical line).
\end{theorem}

\begin{proof}
The assertion follows directly from Lemmas~\ref{lem:regular_U_zero}, \ref{lem:no_regular_crossing}, and~\ref{lem:loop_combinations}: in the absence of loops among the trajectories $U(\sigma, t) = 0$, all $m$ trajectories of $U$ are regular and yield exactly $m$ zeros on the critical line $\sigma = \tfrac{1}{2}$, and by the Riemann--von Mangoldt formula no further zeros can exist in the critical strip for $t \in (t_k, t_{k+m}]$. \qedhere
\end{proof}

\begin{corollary}[Alternative formulation of the Riemann hypothesis]
\label{cor:alt_RH}
If on no special anchor Gram interval $\bar{\mathcal{G}}_{k+1}^{(m)}$ do any two local zero trajectories of $U(\sigma, t)$ form a loop, then all zero trajectories $U(\sigma, t) = 0$ intersect the critical line $\sigma = \tfrac{1}{2}$, and all nontrivial zeros of the Riemann zeta function lie on the critical line.
\end{corollary}

Corollary~\ref{cor:alt_RH} reduces the validity of the Riemann hypothesis to the topology of the zero level curves $U(\sigma, t) = 0$: one must determine under what conditions two regular trajectories $U(\sigma, t) = 0$ entering from $\sigma \to +\infty$ can reconnect and close into a loop without reaching the critical line. Such a continuous topological transition can occur only when the level set $U = 0$ passes through a critical (saddle) bifurcation point $(\sigma_0, t_0)$ at which both partial derivatives vanish simultaneously ($\nabla U(\sigma_0, t_0) = (0, 0)$).

\begin{lemma}[Analytical condition for a saddle point of $U(\sigma, t)$]
\label{lem:saddle_condition}
Let $W(\sigma, t) = \zeta(\sigma + it)\,e^{i\theta(t)} = U(\sigma, t) + iV(\sigma, t)$ in the strip $0 < \sigma < 1$, $t > 0$. Then:
\begin{enumerate}
  \item The real and imaginary parts $U(\sigma, t)$ and $V(\sigma, t)$ satisfy the modified Cauchy--Riemann equations
  \begin{equation}
    U_t = -V_\sigma - \theta'(t)\,V, \qquad V_t = U_\sigma + \theta'(t)\,U.
    \label{eq:mod_CR}
  \end{equation}
  \item Along the critical line $\sigma = \tfrac{1}{2}$, we have $U_\sigma(\tfrac{1}{2}, t) = -\theta'(t)\,Z(t)$; hence at a point $(\tfrac{1}{2}, t^*)$ on the trajectory $U(\tfrac{1}{2}, t^*) = 0$, the saddle-point condition $\nabla U(\tfrac{1}{2}, t^*) = (0, 0)$ is equivalent to $Z(t^*) = Z'(t^*) = 0$ (a multiple zero of the zeta function on the critical line).
  \item Off the critical line ($\sigma_0 \ne \tfrac{1}{2}$, $V(\sigma_0, t_0) \ne 0$), the saddle-point condition $\nabla U(\sigma_0, t_0) = (0, 0)$ on the level curve $U(\sigma_0, t_0) = 0$ is equivalent to the complex equation
  \begin{equation}
    \zeta'(\sigma_0 + it_0) + \theta'(t_0)\,\zeta(\sigma_0 + it_0) = 0.
    \label{eq:saddle_complex}
  \end{equation}
\end{enumerate}
\end{lemma}

\begin{proof}
1. Since $\zeta(s)$ is analytic in $s = \sigma + it$, we have $\partial_\sigma \zeta = \zeta'(s)$ and $\partial_t \zeta = i\zeta'(s)$. Differentiating $W(\sigma, t) = \zeta(\sigma + it)e^{i\theta(t)}$ yields
\[
  W_\sigma = \zeta'(s)e^{i\theta(t)}, \qquad
  W_t = i\zeta'(s)e^{i\theta(t)} + i\theta'(t)\zeta(s)e^{i\theta(t)} = i W_\sigma + i\theta'(t)W.
\]
Separating real and imaginary parts in $U_t + iV_t = i(U_\sigma + iV_\sigma) + i\theta'(t)(U + iV) = (-V_\sigma - \theta'(t)V) + i(U_\sigma + \theta'(t)U)$ gives system~\eqref{eq:mod_CR}.

2. On the critical line $\sigma = \tfrac{1}{2}$, we have $V(\tfrac{1}{2}, t) \equiv 0$, $V_t(\tfrac{1}{2}, t) \equiv 0$, and $U(\tfrac{1}{2}, t) = Z(t)$, so the second equation of~\eqref{eq:mod_CR} yields $U_\sigma(\tfrac{1}{2}, t) = -\theta'(t)Z(t)$. Hence when $Z(t^*) = 0$, we have $U_\sigma(\tfrac{1}{2}, t^*) = 0$, and the condition $\nabla U(\tfrac{1}{2}, t^*) = (0, 0)$ reduces to $U_t(\tfrac{1}{2}, t^*) = Z'(t^*) = 0$.

3. If $U = U_\sigma = U_t = 0$ at $(\sigma_0, t_0)$, then~\eqref{eq:mod_CR} gives $V_t = 0$ and $V_\sigma = -\theta'(t_0)V$. Therefore $W_\sigma = U_\sigma + iV_\sigma = -i\theta'(t_0)V = -\theta'(t_0)(U + iV) = -\theta'(t_0)W$. Dividing by $e^{i\theta(t_0)} \ne 0$ yields~\eqref{eq:saddle_complex}; the converse follows by separating real and imaginary parts in $W_\sigma + \theta'(t_0)W = 0$ when $U(\sigma_0, t_0) = 0$. \qedhere
\end{proof}

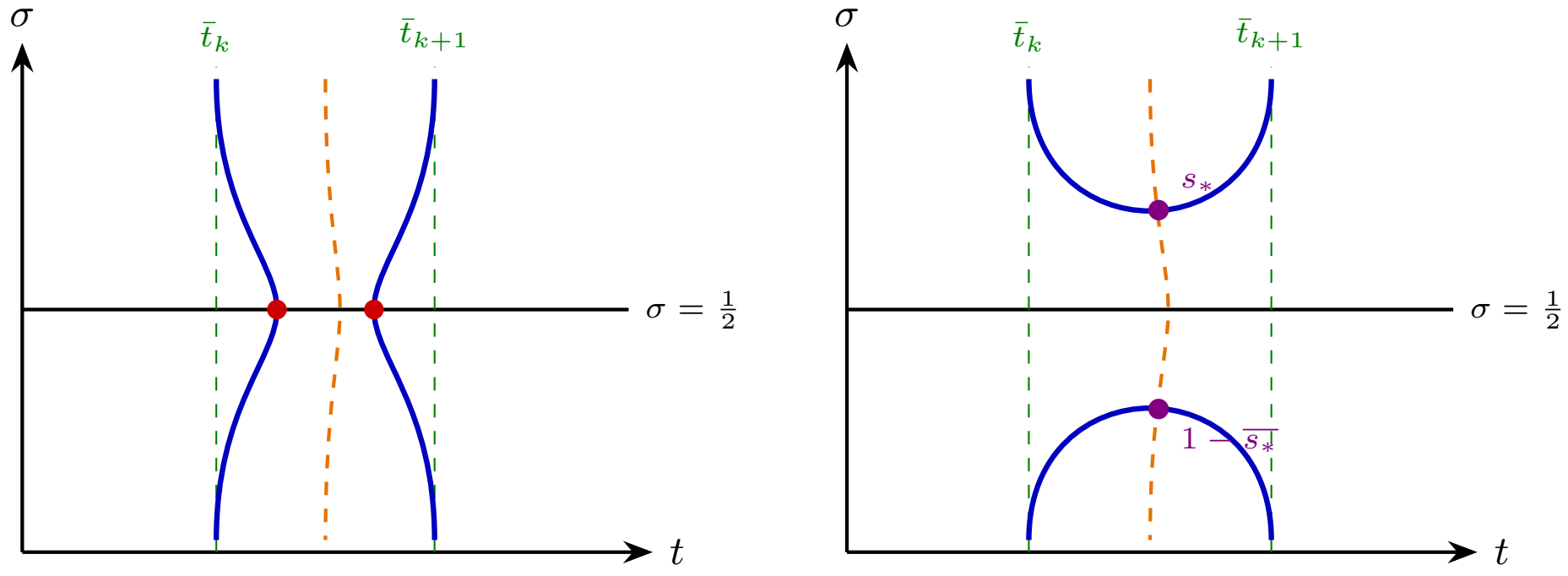
\begin{figure}[htbp]
\centering
\begin{tikzpicture}[>=Stealth, scale=0.95]
  % Left panel: regular case
  \begin{scope}[shift={(0,0)}]
    \draw[->, thick] (0,0) -- (5.2,0) node[right, font=\small] {$t$};
    \draw[->, thick] (0,0) -- (0,4.2) node[above, font=\small] {$\sigma$};
    \draw[thick] (0,2.0) -- (5.0,2.0) node[right, font=\scriptsize] {$\sigma=\frac{1}{2}$};
    \draw[dashed, green!50!black] (1.6,0) -- (1.6,4.0) node[above, font=\scriptsize] {$\bar{t}_k$};
    \draw[dashed, green!50!black] (3.4,0) -- (3.4,4.0) node[above, font=\scriptsize] {$\bar{t}_{k+1}$};

    % Trajectories U=0
    \draw[very thick, blue!75!black] (1.6,3.9) .. controls (1.6,2.8) and (2.1,2.4) .. (2.1,2.0)
                                  .. controls (2.1,1.6) and (1.6,1.2) .. (1.6,0.1);
    \draw[very thick, blue!75!black] (3.4,3.9) .. controls (3.4,2.8) and (2.9,2.4) .. (2.9,2.0)
                                  .. controls (2.9,1.6) and (3.4,1.2) .. (3.4,0.1);

    % Curved regular trajectory V=0
    \draw[dashed, thick, orange!90!black] (2.5,3.9) .. controls (2.5,2.8) and (2.62,2.4) .. (2.62,2.0)
                                          .. controls (2.62,1.6) and (2.5,1.2) .. (2.5,0.1);

    \fill[red!80!black] (2.1,2.0) circle (2.3pt);
    \fill[red!80!black] (2.9,2.0) circle (2.3pt);
    \node[font=\small\bfseries] at (2.5, -0.6) {(a) Retention of zeros on $\sigma=\frac{1}{2}$};
  \end{scope}

  % Right panel: U=0 loops and curved V=0 trajectory
  \begin{scope}[shift={(6.8,0)}]
    \draw[->, thick] (0,0) -- (5.2,0) node[right, font=\small] {$t$};
    \draw[->, thick] (0,0) -- (0,4.2) node[above, font=\small] {$\sigma$};
    \draw[thick] (0,2.0) -- (5.0,2.0) node[right, font=\scriptsize] {$\sigma=\frac{1}{2}$};
    \draw[dashed, green!50!black] (1.5,0) -- (1.5,4.0) node[above, font=\scriptsize] {$\bar{t}_k$};
    \draw[dashed, green!50!black] (3.5,0) -- (3.5,4.0) node[above, font=\scriptsize] {$\bar{t}_{k+1}$};

    % Symmetric U=0 loops (upper and lower)
    \draw[very thick, blue!75!black] (1.5,3.9) .. controls (1.5,2.45) and (3.5,2.45) .. (3.5,3.9);
    \draw[very thick, blue!75!black] (1.5,0.1) .. controls (1.5,1.55) and (3.5,1.55) .. (3.5,0.1);

    % Curved regular trajectory V=0
    \draw[dashed, thick, orange!90!black] (2.5,3.9) .. controls (2.5,2.8) and (2.65,2.4) .. (2.65,2.0)
                                          .. controls (2.65,1.6) and (2.5,1.2) .. (2.5,0.1);

    % Symmetric off-critical zeros at intersections of U=0 loops and V=0
    \fill[violet] (2.57,2.82) circle (2.4pt) node[font=\scriptsize, anchor=south west] at (2.62,2.84) {$s_*$};
    \fill[violet] (2.57,1.18) circle (2.4pt) node[font=\scriptsize, anchor=north west] at (2.62,1.16) {$1-\overline{s_*}$};

    \node[font=\small\bfseries] at (2.5, -0.6) {(b) Loops $U=0$ and shift off $\sigma=\frac{1}{2}$};
  \end{scope}
\end{tikzpicture}
\caption{Topological mechanism of off-critical zero shift: (a) regular passage of the branches $U(\sigma,t)=0$ (blue curves) across the critical line; (b) closure of $U=0$ trajectories into symmetric loops and their intersection with $V(\sigma,t)=0$ (orange dashed curve) at off-critical pairs $s_*$ and $1-\overline{s_*}$ away from $\sigma=\frac{1}{2}$.}
\label{fig:loop_mechanism}
\end{figure}

We summarize the conclusions of this section as follows.

\begin{remark}[Scope of the phase-topological approach and transition to the analysis of $\zeta(s)$]
\label{rem:section2_summary}
The results of this section provide a complete answer to the first question—concerning the \emph{geometric mechanism} by which nontrivial zeros can leave the critical line:
\begin{enumerate}
  \item Within a special anchor Gram interval $\bar{\mathcal{G}}_{k+1}^{(m)}$, zeros can shift off $\sigma = \tfrac{1}{2}$ only if at least two trajectories of the real part $U(\sigma, t) = 0$ close into a loop (Theorem~\ref{thm:necessary_shift_condition}).
  \item The formation of such a loop requires a critical (saddle) bifurcation point $(\sigma_0, t_0)$ on the zero level $U(\sigma_0, t_0) = 0$ where both partial derivatives vanish simultaneously ($\nabla U(\sigma_0, t_0) = (0, 0)$), which is equivalent to $Z(t_0) = Z'(t_0) = 0$ when $\sigma_0 = \tfrac{1}{2}$, or to the complex equation $\zeta'(s_0) + \theta'(t_0)\zeta(s_0) = 0$ when $\sigma_0 > \tfrac{1}{2}$ (Lemma~\ref{lem:saddle_condition}).
\end{enumerate}

At the same time, it is essential to emphasize the methodological boundary of this result. Every deduction in this section relies solely on the continuity of $W(\sigma, t) = \zeta(s)e^{i\theta(t)}$, the functional equation (symmetry about $\sigma = \tfrac{1}{2}$), and the asymptotics as $\sigma \to +\infty$. It is well known that certain other functions in the Selberg class (such as the Davenport--Heilbronn zeta function) share all of these properties, yet possess saddle points on $U = 0$, form loops, and have zeros off the critical line.

Consequently, passing to the representation $W(\sigma, t) = U(\sigma, t) + iV(\sigma, t)$ does not by itself rule out $\nabla U = 0$, but performs a rigorous reduction of the problem: to answer the second question—\emph{why the zeros of the Riemann zeta function specifically remain on the critical line}—it is necessary and sufficient to exclude saddle points on $U = 0$ in the strip $\tfrac{1}{2} \le \sigma < 1$ using specific arithmetic and analytic properties of $\zeta(s)$ beyond the functional equation alone. This is the subject of the next section.
\end{remark}

\begin{figure}[htbp]
\centering
\includegraphics[width=\textwidth]{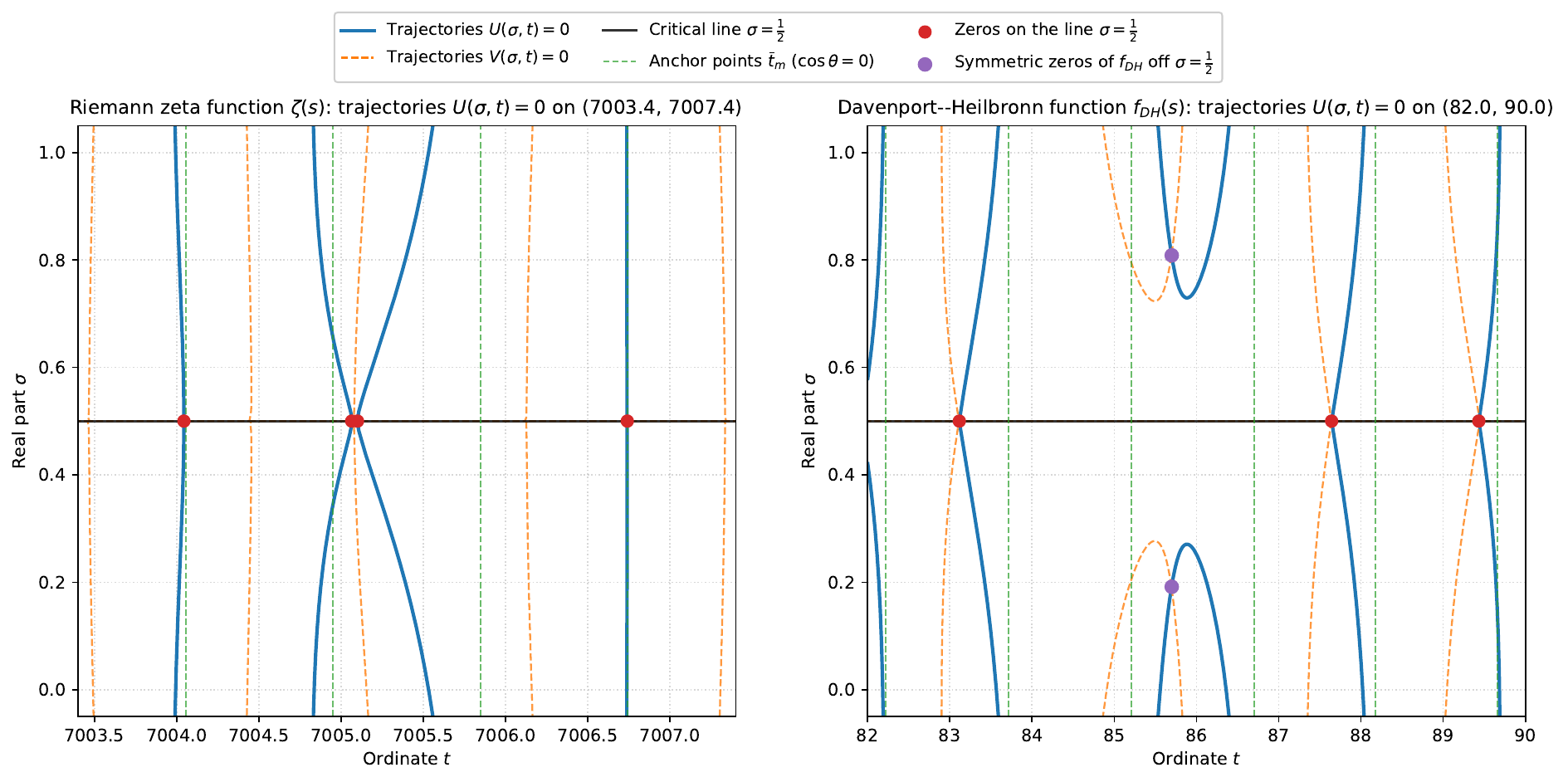}
\caption{Comparison of the level curves $U(\sigma,t)=0$ (solid blue curves) and $V(\sigma,t)=0$ (orange dashed curves) in the critical strip $\sigma \in [0,1]$ for the Riemann zeta function $\zeta(s)$ near the Lehmer pair $t \approx 7005.08$ (left) and the Davenport--Heilbronn zeta function $f_{DH}(s)$ near the off-critical zero pair $t \approx 85.70$ (right).}
\label{fig:zeta_vs_dh}
\end{figure}

\begin{remark}[Comparison with the Davenport--Heilbronn zeta function]
\label{rem:dh_comparison}
The geometric classification developed above applies to the entire class of $L$-functions satisfying a Riemann-type functional equation, without assuming an Euler product. A telling counterexample is the Davenport--Heilbronn zeta function $f_{DH}(s)$, which satisfies a functional equation with conductor $q=5$ and phase $\theta_{DH}(t) = \theta(t) + \frac{t}{2}\ln 5$, yet possesses infinitely many zeros off the critical line~\cite{Titchmarsh1988}. As illustrated in Fig.~\ref{fig:zeta_vs_dh}, for the Riemann zeta function $\zeta(s)$, even in the vicinity of the anomalously close Lehmer pair ($t \approx 7005.08$), the trajectories $U(\sigma,t)=0$ reach the critical line $\sigma = \frac{1}{2}$ without merging, whereas for $f_{DH}(s)$ near its first off-critical zero ($s_0 \approx 0.8085 + 85.6993i$), two branches of $U_{DH}(\sigma,t)=0$ form a closed loop intersecting $V_{DH}(\sigma,t)=0$ symmetrically about $\sigma = \frac{1}{2}$.
\end{remark}

\section{Approximation of Zero Trajectories $U(\sigma, t) = 0$ and a Finite-Step Criterion}
\label{sec:U_trajectories_analysis}

By the results of the preceding section (Corollary~\ref{cor:alt_RH} and Remark~\ref{rem:section2_summary}), the validity of the Riemann hypothesis reduces to tracking the evolution of the zero level curves $U(\sigma, t) = 0$ as the real part $\sigma$ decreases from $+\infty$ to $\tfrac{1}{2}$ and ruling out loop formation (as well as critical saddle points on the level $U = 0$). A central contribution of the first sections (Sections~\ref{sec:special_gram_intervals} and~\ref{sec:anchor_points}) is that the properties of a \emph{special anchor Gram interval} $\bar{\mathcal{G}}_{r+1}^{(\ell)} = (t_r, t_{r+\ell}]$ localize this global problem to the compact interval $[t_r, t_{r+\ell}]$. First, because state $A_4$ holds at the endpoints (Lemma~\ref{lem:A4_special_gram}), the boundary Gram points $t_r$ and $t_{r+\ell}$ are strictly separated from zeros on the critical line ($\gamma_r < t_r < \gamma_{r+1}$ and $\gamma_{r+\ell} < t_{r+\ell} < \gamma_{r+\ell+1}$), ensuring $U(\tfrac{1}{2}, t_r) \ne 0$ and $U(\tfrac{1}{2}, t_{r+\ell}) \ne 0$, while the total zero count $\Delta N = \ell$ remains strictly confined inside $(t_r, t_{r+\ell}]$. Second, the global bijection $\bar{\Phi}(\gamma_m) = \bar{t}_m$ and the conservation law $\Delta N = \ell$ fix the exact number of trajectories ($\ell$ branches originating as $\sigma \to +\infty$ from the anchor points $\bar{t}_{r+1}, \dots, \bar{t}_{r+\ell}$). Finally, the state classification $A_1, A_2, A_3, A_4$ isolates within $\bar{\mathcal{G}}_{r+1}^{(\ell)}$ the specific anchor intervals $\bar{G}_k = (\bar{t}_k, \bar{t}_{k+1}]$ of type $A_1$ in which two ordinates approach one another and require local stability verification.

A constructive approach to this analysis replaces the continuous descent in $\sigma$ by a discrete sequence of macro-steps $\sigma_0 > \sigma_1 > \dots > \sigma_M = \tfrac{1}{2}$ and subdivides each macro-step into a finite chain of elementary micro-steps $U^{(0)}(t), U^{(1)}(t), \dots, U^{(K)}(t)$ via a binomial-Euler expansion of $U(\sigma, t)$. In building this discrete framework, two methodological features must be kept in view:
\begin{enumerate}
  \item \textbf{Control of local extrema in $A_1$-configurations.}
  As two adjacent roots of $U(\sigma, t)$ inside a single anchor interval $\bar{G}_k = (\bar{t}_k, \bar{t}_{k+1}]$ (candidates for a Lehmer pair) draw closer together, the local extremum $M_q$ between them shrinks. Hence the mere decay of micro-perturbations $m_{q+1} \to 0$ does not by itself prevent root coalescence unless $M_q$ remains bounded away from zero along the entire descent to $\sigma = \tfrac{1}{2}$.
  \item \textbf{Methodological barrier (the Davenport--Heilbronn test).}
  Because Selberg-class functions lacking an Euler product (such as the Davenport--Heilbronn zeta function) admit an analogous Euler--Maclaurin expansion while possessing zeros off the critical line, the finite-step apparatus developed below serves as an analytical and computational reduction tool providing a sufficient finite-step criterion for the absence of loops (a new equivalent formulation of the Riemann hypothesis).
\end{enumerate}

In this section, we derive the binomial-Euler representation of $U(\sigma, t)$, prove exponential decay of its tail with the explicit truncation threshold $K = \lceil 2N\log N \rceil$, and formulate a finite-step criterion for the preservation of simple zeros on special anchor Gram intervals.

\subsection{Binomial-Euler expansion of $U(\sigma, t)$ and exponential tail estimate}
\label{subsec:U_binomial_series}

To construct discrete functional sequences along the trajectory $U(\sigma, t) = 0$, we use the classical Euler--Maclaurin summation formula (in Titchmarsh's form~\cite{Titchmarsh1935}) for the Riemann zeta function in the half-plane $\sigma > 0$, $s = \sigma + it \ne 1$:
\begin{equation}
  \zeta(s) = \sum_{n=1}^{N} n^{-s} - \frac{1}{2}N^{-s} - \frac{N^{1-s}}{1-s}
    + s \int_{N}^{\infty} \frac{[u] - u + \tfrac{1}{2}}{u^{s+1}}\,du,
  \label{eq:titchmarsh_zeta}
\end{equation}
where $[u]$ denotes the integer part of $u$, and $N \ge 2$ is the truncation parameter of the Dirichlet series.

Fix the truncation length $N = \lfloor t/\pi \rfloor$ (so that $N \ge 3$ for $t \ge t_0 \approx 9.6669$) and define the \emph{modified remainder}
\begin{equation}
  R(\sigma, t) = \frac{N^{1-s}}{1-s} - s \int_{N}^{\infty} \frac{[u] - u + \tfrac{1}{2}}{u^{s+1}}\,du.
  \label{eq:mod_remainder}
\end{equation}

\begin{lemma}[Uniform convergence and Bernoulli expansion of the modified remainder]
\label{lem:R_bernoulli}
For any integer $K \ge 1$, the modified remainder~\eqref{eq:mod_remainder} admits the expansion
\begin{equation}
  R(\sigma, t) = \frac{N^{1-s}}{1-s} - \sum_{\nu=1}^{K} T_\nu - R_K,
  \label{eq:R_bernoulli_expansion}
\end{equation}
where
\begin{align*}
  T_\nu &= \frac{B_{2\nu}}{(2\nu)!}\, s(s+1)\cdots(s+2\nu-2)\, N^{-s-2\nu+1}, \\
  R_K &= s(s+1)\cdots(s+2K-1) \int_{N}^{\infty} \frac{\overline{B}_{2K}(u)}{(2K)!\, u^{s+2K}}\,du,
\end{align*}
$B_{2\nu}$ are the Bernoulli numbers, and $\overline{B}_{2K}(u) = B_{2K}(u - [u])$ are the periodic Bernoulli polynomials. For $N = \lfloor t/\pi \rfloor$, the series and integral remainder converge uniformly for $\sigma \in [\tfrac{1}{2}, 1]$, with $|T_\nu| = O(t^{1-2\nu-\sigma})$ and $|R_K| = O(t^{1-2K-\sigma})$ as $t \to \infty$.
\end{lemma}

\begin{proof}
Representation~\eqref{eq:R_bernoulli_expansion} follows from~\eqref{eq:mod_remainder} by $2K$-fold integration by parts of $\int_{N}^{\infty} ([u] - u + \tfrac{1}{2}) u^{-s-1}\,du$, using $\overline{B}'_m(u) = m \overline{B}_{m-1}(u)$ and $\overline{B}_{2\nu}(N) = B_{2\nu}$. Since $|\overline{B}_{2K}(u)| \le |B_{2K}|$ uniformly in $u \in \mathbb{R}$, setting $N = \lfloor t/\pi \rfloor$ bounds the integral by $O(N^{1-\sigma-2K}) = O(t^{1-\sigma-2K})$, while the product $s(s+1)\cdots(s+2K-1)$ is $O(t^{2K})$, yielding $|R_K| = O(t^{1-\sigma-2K})$ (and similarly $|T_\nu| = O(t^{1-\sigma-2\nu})$) uniformly for $\sigma \in [\tfrac{1}{2}, 1]$. \qedhere
\end{proof}

We now expand $n^{-\sigma}$ and $N^{-\sigma}$ in~\eqref{eq:titchmarsh_zeta} into binomial series in order to separate the dependence on $\sigma$ from the oscillatory factors depending solely on $t$. For each integer $n \ge 2$, we have $0 < \frac{n-1}{n} < 1$, whence
\begin{equation}
  n^{-s} = n^{-\sigma} e^{-it\log n},
  \qquad
  n^{-\sigma} = \Bigl(1 - \frac{n-1}{n}\Bigr)^{\sigma}
  = \sum_{k=0}^{\infty} (-1)^k \binom{\sigma}{k} \Bigl(\frac{n-1}{n}\Bigr)^k,
  \label{eq:binomial_n}
\end{equation}
and similarly for $N \ge 2$:
\begin{equation}
\begin{aligned}
  N^{-\sigma} = \Bigl(1 - \frac{N-1}{N}\Bigr)^{\sigma}
  = \sum_{k=0}^{\infty} (-1)^k \binom{\sigma}{k} \Bigl(\frac{N-1}{N}\Bigr)^k,\\
  -\frac{1}{2}N^{-s} = -\frac{1}{2}e^{-it\log N} \sum_{k=0}^{\infty} (-1)^k \binom{\sigma}{k} \Bigl(\frac{N-1}{N}\Bigr)^k.
\end{aligned}
  \label{eq:binomial_N}
\end{equation}

Substituting~\eqref{eq:binomial_n} and~\eqref{eq:binomial_N} into~\eqref{eq:titchmarsh_zeta} (separating the leading term $1^{-s} = 1$) and interchanging the order of summation in $n$ and $k$, justified by the absolute convergence of the binomial series for $\frac{n-1}{n} < 1$, we obtain
\[
  \zeta(\sigma + it)
  = 1 + \sum_{k=0}^{\infty} (-1)^k \binom{\sigma}{k}
  \left[
    \sum_{n=2}^{N} \Bigl(\frac{n-1}{n}\Bigr)^k e^{-it\log n}
    - \frac{1}{2}\Bigl(\frac{N-1}{N}\Bigr)^k e^{-it\log N}
  \right]
  - R(\sigma, t).
\]
Denoting the inner sums by
\begin{equation}
  S_k(t) = \sum_{n=2}^{N} \Bigl(\frac{n-1}{n}\Bigr)^k e^{-it\log n}
         - \frac{1}{2}\Bigl(\frac{N-1}{N}\Bigr)^k e^{-it\log N},
  \qquad k \ge 0,
  \label{eq:Sk_def}
\end{equation}
we have
\begin{equation}
  \zeta(\sigma + it) = 1 + \sum_{k=0}^{\infty} (-1)^k \binom{\sigma}{k} S_k(t) - R(\sigma, t).
  \label{eq:zeta_Sk}
\end{equation}

\begin{lemma}[Estimate of $S(k, N)$ and exponential decay of the binomial tail]
\label{lem:Sk_and_tail_bound}
Let $S(k, N) = \sum_{n=2}^{N} \bigl(1 - \frac{1}{n}\bigr)^k$ with $N = \lfloor t/\pi \rfloor \ge 3$. Then:
\begin{enumerate}
  \item For all $k \ge 0$, $S(k, N) \le N e^{-k/N}$ and $|S_k(t)| \le \frac{3}{2} S(k, N)$.
  \item For every $\sigma \in (0, 1)$, there exists a constant $C(\sigma) > 0$ such that for all $K > N\log N$ the tail of the binomial series satisfies
  \[
    \sum_{k=K}^{\infty} \left|(-1)^k \binom{\sigma}{k} S_k(t)\right|
    \le \frac{3}{2} \sum_{k=K}^{\infty} \left|(-1)^k \binom{\sigma}{k}\right| S(k, N)
    \le \frac{3}{2} C(\sigma)\, N^2\, K^{-\sigma-1}\, e^{-K/N},
  \]
  so the tail decays exponentially in $K/N$ even as $t \to \infty$.
\end{enumerate}
\end{lemma}

\begin{proof}
1. For each $n \in \{2, \dots, N\}$, we have $1 - \frac{1}{n} \le 1 - \frac{1}{N} \le e^{-1/N}$, whence $S(k, N) \le (N - 1)e^{-k/N} \le N e^{-k/N}$. Moreover, the last term at $n = N$ equals $\bigl(1 - \frac{1}{N}\bigr)^k \le S(k, N)$. By the triangle inequality in~\eqref{eq:Sk_def},
\[
  |S_k(t)| \le \sum_{n=2}^{N} \Bigl(1 - \frac{1}{n}\Bigr)^k + \frac{1}{2}\Bigl(1 - \frac{1}{N}\Bigr)^k \le \frac{3}{2} S(k, N).
\]

2. Since for $\sigma \in (0, 1)$ and $k \ge 1$ we have
\[
  \left|(-1)^k \binom{\sigma}{k}\right|
  = \frac{\Gamma(k - \sigma)}{|\Gamma(-\sigma)|\, \Gamma(k + 1)}
  \le C_0(\sigma)\, k^{-\sigma-1},
\]
for all $k \ge K > N\log N$ the factor $k^{-\sigma-1}$ is bounded by $K^{-\sigma-1}$. Summing the geometric series over $k \ge K$ gives
\begin{align*}
  \sum_{k=K}^{\infty} \left|(-1)^k \binom{\sigma}{k}\right| S(k, N)
  &\le C_0(\sigma)\, K^{-\sigma-1} N \sum_{k=K}^{\infty} e^{-k/N}\\
  &= \frac{C_0(\sigma)\, N\, K^{-\sigma-1}\, e^{-K/N}}{1 - e^{-1/N}}
\le C(\sigma)\, N^2\, K^{-\sigma-1}\, e^{-K/N}\,
\end{align*}
because $(1 - e^{-1/N})^{-1} = O(N)$ for $N \ge 3$. Multiplying by $\frac{3}{2}$ completes the proof. \qedhere
\end{proof}
Passing from $\zeta(\sigma + it)$ to the real-valued function $U(\sigma, t) = \operatorname{Re}\bigl(\zeta(\sigma + it)e^{i\theta(t)}\bigr)$, we multiply~\eqref{eq:zeta_Sk} by $e^{i\theta(t)}$ and take real parts:
\[
  U(\sigma, t) = \cos\theta(t)
    + \operatorname{Re}\!\left(e^{i\theta(t)} \sum_{k=0}^{\infty} (-1)^k \binom{\sigma}{k} S_k(t)\right)
    - \operatorname{Re}\!\bigl(e^{i\theta(t)} R(\sigma, t)\bigr).
\]
Set, for all $k \ge 0$,
\begin{equation}
\begin{aligned}
Q_k(t) &= \operatorname{Re}\!\bigl(e^{i\theta(t)} S_k(t)\bigr)\\
&= \sum_{n=2}^{N} \Bigl(\frac{n-1}{n}\Bigr)^k \cos(\theta(t) - t\log n)
-\frac{1}{2}\Bigl(\frac{N-1}{N}\Bigr)^k \cos(\theta(t) - t\log N).
\end{aligned}
\label{eq:Qk_def}
\end{equation}
Note that in~\eqref{eq:Qk_def} the index $n$ starts at $n = 2$, since for $k \ge 1$ the factor $\bigl(\frac{n-1}{n}\bigr)^k$ vanishes at $n = 1$ (while the $n = 1$ term for $k = 0$ is separated as $\cos\theta(t)$). Isolating the $k = 0$ term (where $(-1)^0\binom{\sigma}{0} = 1$), we obtain the desired representation for $U(\sigma, t)$:
\begin{equation}
U(\sigma, t) = \cos\theta(t) + Q_0(t)
	+\sum_{k=1}^{\infty} (-1)^k \binom{\sigma}{k} Q_k(t)
	-S_R(\sigma, t),
\label{eq:U-sigma-t-final}
\end{equation}
where $S_R(\sigma, t) = \operatorname{Re}\bigl(e^{i\theta(t)} R(\sigma, t)\bigr)$, and because $|Q_k(t)| \le |S_k(t)| \le \frac{3}{2}S(k, N)$, the coefficients $Q_k(t)$ inherit the same exponential tail bound:
\begin{equation}
\sum_{k=K}^{\infty} \left|(-1)^k \binom{\sigma}{k} Q_k(t)\right|
\le \sum_{k=K}^{\infty} \left|(-1)^k \binom{\sigma}{k} S_k(t)\right|
\le \frac{3}{2} C(\sigma)\, N^2\, K^{-\sigma-1}\, e^{-K/N}.
\label{eq:Qk_tail_bound}
\end{equation}

\subsection{Choice of the truncation threshold $K$, increment along a trajectory, and approximating function sequence}
\label{subsec:U_sequence_steps}

Before forming the difference of values of $U(\sigma, t)$ under a step in $\sigma$, we establish an explicit logarithmic dependence of the truncation threshold $K$ on $N = \lfloor t/\pi \rfloor$ ensuring that the tail of the binomial series~\eqref{eq:Qk_tail_bound} is strictly absorbed by the modified remainder.

\begin{lemma}[Tail absorption condition and choice of $K$]
\label{lem:K_choice}
Let $N = \lfloor t/\pi \rfloor \ge 3$ and $\sigma \in (0, 1)$. With the truncation threshold
\begin{equation}
  K = \bigl\lceil 2 N \log N \bigr\rceil,
  \label{eq:K_ceil_formula}
\end{equation}
the tail of the binomial series~\eqref{eq:U-sigma-t-final} satisfies
\[
  \sum_{k=K}^{\infty} \left|(-1)^k \binom{\sigma}{k} Q_k(t)\right|
  \le \frac{3}{2} \sum_{k=K}^{\infty} \left|(-1)^k \binom{\sigma}{k}\right| S(k, N)
  = O\!\left(t^{-1-\sigma} (\log t)^{-\sigma-1}\right),
\]
and is therefore strictly absorbed by the $O(t^{-1-\sigma})$ remainder of the Euler--Maclaurin expansion (Lemma~\ref{lem:R_bernoulli}).
\end{lemma}

\begin{proof}
By Lemma~\ref{lem:Sk_and_tail_bound}, for $K > N\log N$ the tail is bounded by $\frac{3}{2} C(\sigma)\, N^2\, K^{-\sigma-1}\, e^{-K/N}$. Setting $K = c\, N \log N$ ($c > 1$), we obtain $e^{-K/N} = N^{-c}$ and $K^{-\sigma-1} = c^{-\sigma-1} N^{-\sigma-1} (\log N)^{-\sigma-1}$, so the leading order of the tail is
\[
  N^{2 - (\sigma + 1) - c} (\log N)^{-\sigma-1} = N^{1 - \sigma - c} (\log N)^{-\sigma-1}.
\]
Absorption by the $O(N^{-1-\sigma})$ remainder requires $N^{1-\sigma-c} (\log N)^{-\sigma-1} \le C_1\, N^{-1-\sigma}$, or, dividing by $N^{-1-\sigma}$,
\[
  N^{2 - c} \le C_1\, (\log N)^{\sigma + 1}.
\]
For $c = 2$, the left-hand side equals $N^{2-2} = 1$, so the inequality holds for all sufficiently large $N$ with room to spare due to the growing factor $(\log N)^{\sigma+1}$. Taking the smallest integer $K = \lceil 2N\log N \rceil \ge 2N\log N$ and using $N = \lfloor t/\pi \rfloor \asymp t$ yields the estimate $O\bigl(t^{-1-\sigma} (\log t)^{-\sigma-1}\bigr)$. \qedhere
\end{proof}

Now consider the evolution of $U(\sigma, t)$ on a special anchor Gram interval $\bar{\mathcal{G}}_{r+1}^{(\ell)} = (t_r, t_{r+\ell}]$ as the real part decreases from $\sigma_m$ to $\sigma_{m+1}$, where
\[
  \sigma_0 > \sigma_m > \sigma_{m+1} \ge \frac{1}{2}, \qquad \delta_m = \sigma_m - \sigma_{m+1} > 0.
\]
Subtracting representation~\eqref{eq:U-sigma-t-final} at $(\sigma_m, t)$ from that at $(\sigma_{m+1}, t)$ (so that the $\sigma$-independent terms $\cos\theta(t) + Q_0(t)$ cancel), we obtain the exact increment formula:
\begin{equation}
\begin{aligned}
  U(\sigma_{m+1}, t) - U(\sigma_m, t)
  &= \sum_{k=1}^{\infty} (-1)^k \left(\binom{\sigma_{m+1}}{k} - \binom{\sigma_m}{k}\right) Q_k(t)\\
  &- \bigl(S_R(\sigma_{m+1}, t) - S_R(\sigma_m, t)\bigr).
\end{aligned}
  \label{eq:U_diff_series}
\end{equation}
By the mean value theorem, for $0 < \sigma_{m+1} < \sigma_m < 1$ the binomial differences $\Delta_k = \binom{\sigma_{m+1}}{k} - \binom{\sigma_m}{k}$ satisfy $|\Delta_k| \le \delta_m \cdot C_2\, k^{-1-\sigma_{m+1}}$, so the entire series in~\eqref{eq:U_diff_series} (including its tail for $k \ge K = \lceil 2N\log N \rceil$) and the smooth remainder difference $S_R(\sigma_{m+1}, t) - S_R(\sigma_m, t)$ are proportional to the step size $\delta_m$.

\begin{definition}[Sequence of approximating functions across micro-steps]
\label{def:U-sequence}
Let $\sigma_0 > \sigma_m > \sigma_{m+1} \ge \tfrac{1}{2}$, $\delta_m = \sigma_m - \sigma_{m+1} > 0$, and let $\bar{\mathcal{G}}_{r+1}^{(\ell)} = (t_r, t_{r+\ell}]$ be a special anchor Gram interval (Definition~\ref{def:special_anchor_gram}), at whose endpoints the boundary condition $S(t_r + 0) = S(t_{r+\ell} + 0) = 0$ keeps the outer trajectories $U(\sigma, t) = 0$ inside the interval for $\sigma \in [\sigma_{m+1}, \sigma_m]$. For a fixed $K \in \mathbb{N}$, define the chain of functions on $[t_r, t_{r+\ell}]$ by
\begin{equation}
  U^{(0)}(t) = U(\sigma_m, t), \qquad
  U^{(q+1)}(t) = U^{(q)}(t) + (-1)^{q+1} \Delta_{q+1}\, Q_{q+1}(t),
  \label{eq:U_q_recurrence}
\end{equation}
where $\Delta_{q+1} = \binom{\sigma_{m+1}}{q+1} - \binom{\sigma_m}{q+1}$ for $q = 0, \dots, K-1$.
\end{definition}

By Lemma~\ref{lem:K_choice} and the smoothness of $S_R(\sigma, t)$, for every $\varepsilon > 0$, sufficiently small $\delta_m$, and $K \ge \lceil 2N\log N \rceil$ ($N = \lfloor t_{r+\ell}/\pi \rfloor$), we have the uniform approximation bound
\[
  \max_{t \in [t_r, t_{r+\ell}]} \bigl|U^{(K)}(t) - U(\sigma_{m+1}, t)\bigr| < \varepsilon.
\]

Consider now the behavior of roots in a critical configuration of type $A_1$ (Section~\ref{sec:anchor_points}), where two zero ordinates of $U^{(q)}(t)$ lie inside a single anchor interval $\bar{G}_k = (\bar{t}_k, \bar{t}_{k+1}]$ (candidates for a Lehmer pair and subsequent loop formation $U = 0$). Let $\gamma_k^{(q)}$ be a simple zero of $U^{(q)}(t)$, and let $I_k^{(q)} = (\gamma_k^{(q)} - h, \gamma_k^{(q)} + h)$ ($h > 0$) be an isolating neighborhood containing no other zeros of $U^{(q)}(t)$. Define the pair of quantities
\begin{equation}
\begin{aligned}
  m_{q+1} &= \max_{t \in I_k^{(q)}} \bigl|(-1)^{q+1}\, \Delta_{q+1}\, Q_{q+1}(t)\bigr|,\\
  M_q &= \min\Bigl\{\max_{t \in [\gamma_k^{(q)}, \gamma_k^{(q)} + h]} |U^{(q)}(t)|,\; \max_{t \in [\gamma_k^{(q)} - h, \gamma_k^{(q)}]} |U^{(q)}(t)|\Bigr\}.
\end{aligned}
  \label{eq:mq_Mq_pair}
\end{equation}

\begin{lemma}[Local stability of a simple zero along the micro-step chain]
\label{lem:micro_step_stability}
1. For fixed $\delta_m > 0$ and $h > 0$ (in the regular regime where $M_q \to M^* > 0$), we have $\lim_{q \to \infty} m_q = 0$, hence $\lim_{q \to \infty} \frac{m_{q+1}}{M_q} = 0$, and $0 < m_{q+1} < M_q$ for all $q \ge q_0$.
2. At every micro-step $q \to q+1$ satisfying $m_{q+1} < M_q$, the function $U^{(q+1)}(t)$ changes sign on $I_k^{(q)} = (\gamma_k^{(q)} - h, \gamma_k^{(q)} + h)$ and therefore possesses at least one zero $\gamma_k^{(q+1)} \in I_k^{(q)}$.
\end{lemma}

\begin{proof}
1. Exponential decay $m_{q+1} = O\bigl(\delta_m N (q+1)^{-1-\sigma_{m+1}} e^{-(q+1)/N}\bigr) \to 0$ as $q \to \infty$ follows from Lemma~\ref{lem:Sk_and_tail_bound}. When $M_q \to M^* > 0$, we get $m_{q+1}/M_q \to 0$, so $m_{q+1} < M_q$ for all sufficiently large $q$.

2. Since $\gamma_k^{(q)}$ is a simple zero of the continuous function $U^{(q)}(t)$ on $I_k^{(q)}$, there exist points $t_- \in [\gamma_k^{(q)} - h, \gamma_k^{(q)}]$ and $t_+ \in [\gamma_k^{(q)}, \gamma_k^{(q)} + h]$ at which $U^{(q)}(t_-)$ and $U^{(q)}(t_+)$ have opposite signs and magnitude at least $M_q$. Assuming without loss of generality that $U^{(q)}(t_-) \le -M_q$ and $U^{(q)}(t_+) \ge M_q$, the condition $m_{q+1} < M_q$ implies
\[
  U^{(q+1)}(t_-) = U^{(q)}(t_-) + (-1)^{q+1}\Delta_{q+1}Q_{q+1}(t_-) \le -M_q + m_{q+1} < 0,
\]
\[
  U^{(q+1)}(t_+) = U^{(q)}(t_+) + (-1)^{q+1}\Delta_{q+1}Q_{q+1}(t_+) \ge M_q - m_{q+1} > 0.
\]
By the Bolzano--Cauchy intermediate value theorem, the continuous function $U^{(q+1)}(t)$ vanishes at some point in $(t_-, t_+) \subset I_k^{(q)}$. \qedhere
\end{proof}

\begin{figure}[htbp]
\centering
\begin{tikzpicture}[>=Stealth, scale=1.0]
  % Perturbation corridor +- m_{q+1}
  \fill[blue!10] (1.5, -0.75) rectangle (6.5, 0.75);
  \draw[dashed, blue!70!black] (1.5, 0.75) -- (6.5, 0.75) node[right, font=\scriptsize] {$+m_{q+1}$};
  \draw[dashed, blue!70!black] (1.5, -0.75) -- (6.5, -0.75) node[right, font=\scriptsize] {$-m_{q+1}$};

  % Levels +- M_q
  \draw[dotted, red!80!black, thick] (1.5, 1.45) -- (6.5, 1.45) node[right, font=\scriptsize] {$+M_q$};
  \draw[dotted, red!80!black, thick] (1.5, -1.45) -- (6.5, -1.45) node[right, font=\scriptsize] {$-M_q$};

  % Boundaries of I_k^{(q)}
  \draw[dashed, gray] (1.8, -1.9) -- (1.8, 1.9);
  \draw[dashed, gray] (6.2, -1.9) -- (6.2, 1.9);
  \node[font=\scriptsize, below] at (1.8, -1.9) {$\gamma_k^{(q)} - h$};
  \node[font=\scriptsize, below] at (6.2, -1.9) {$\gamma_k^{(q)} + h$};

  % Perturbation curve (-1)^{q+1}\Delta_{q+1} Q_{q+1}(t)
  \draw[thick, green!55!black, dash dot] (1.5, 0.50) .. controls (3.0, 0.42) and (5.0, 0.35) .. (6.5, 0.30);
  \node[font=\scriptsize, green!45!black, anchor=west] at (6.55, 0.30) {$(-1)^{q+1}\Delta_{q+1}Q_{q+1}(t)$};

  % Curves U^{(q)}(t) and U^{(q+1)}(t)
  \draw[very thick, black] (1.5, -1.6) .. controls (2.8, -0.9) and (5.2, 0.9) .. (6.5, 1.6);
  \node[font=\small, black, anchor=south west] at (6.45, 1.72) {$U^{(q)}(t)$};

  \draw[thick, blue!80!black, dashed] (1.5, -1.1) .. controls (2.9, -0.5) and (5.3, 1.2) .. (6.5, 1.9);
  \node[font=\small, blue!80!black, anchor=south east] at (6.45, 1.72) {$U^{(q+1)}(t)$};

  % Coordinate axes on top
  \draw[->, thick] (0.6, 0) -- (7.6, 0) node[right, font=\small] {$t$};
  \draw[->, thick] (1.0, -2.2) -- (1.0, 2.2) node[above, font=\small] {$U$};

  % Roots on t-axis
  \fill[black] (4.0, 0) circle (2.2pt) node[above left, font=\scriptsize] {$\gamma_k^{(q)}$};
  \fill[red!80!black] (3.55, 0) circle (2.4pt) node[below right, font=\scriptsize] {$\gamma_k^{(q+1)}$};
\end{tikzpicture}
\caption{Illustration of Lemma~\ref{lem:micro_step_stability}: under the condition $m_{q+1} < M_q$, the perturbation $(-1)^{q+1}\Delta_{q+1}Q_{q+1}(t)$ remains inside the corridor $\pm m_{q+1}$, so $U^{(q+1)}(t)$ preserves opposite signs on $I_k^{(q)-}$ and $I_k^{(q)+}$, guaranteeing a root $\gamma_k^{(q+1)} \in I_k^{(q)}$.}
\label{fig:micro_step}
\end{figure}
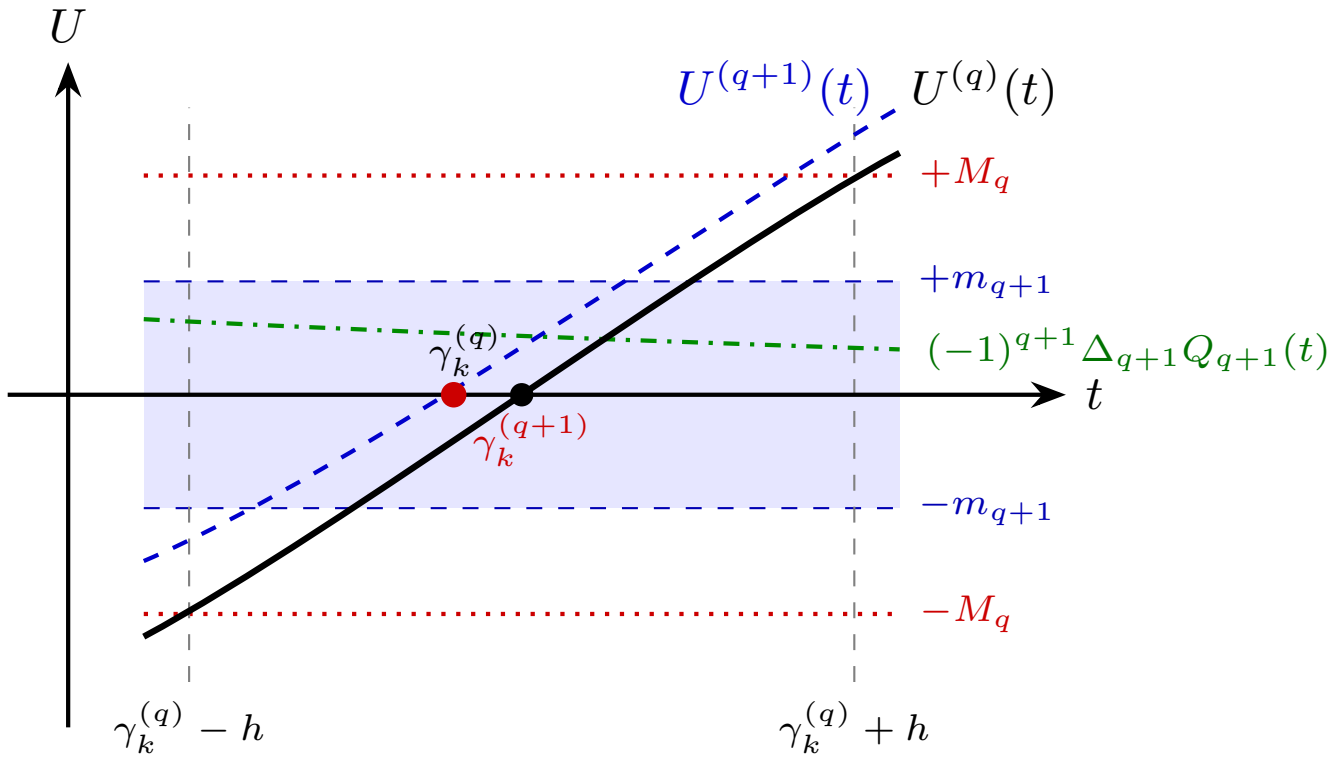

\begin{theorem}[Finite-step criterion for zero preservation and equivalent formulation of the Riemann hypothesis]
\label{thm:discrete_RH_criterion}
If for every special anchor Gram interval $\bar{\mathcal{G}}_{r+1}^{(\ell)} = (t_r, t_{r+\ell}]$ there exists a partition $\sigma_0 > \sigma_1 > \dots > \sigma_M = \tfrac{1}{2}$ such that along the entire sequence of macro-steps $m = 0, \dots, M-1$ and micro-steps $q = 0, \dots, K-1$ ($K = \lceil 2N\log N \rceil$) all $\ell$ zeros of $U^{(q)}(t)$ remain simple and mutually isolated (including candidate pairs in configuration $A_1$), with local extrema bounded below by $M_q \ge c_{r,\ell} > 0$ (so that $m_{q+1} < M_q$ on disjoint neighborhoods $I_k^{(q)}$), then no loops of $U(\sigma, t) = 0$ form on any special anchor Gram interval, and all nontrivial zeros of the Riemann zeta function lie on the critical line $\sigma = \tfrac{1}{2}$.
\end{theorem}
\begin{remark}[Nature of the criterion and localization of the analytical barrier]
\label{rem:section4_summary}
Theorem~\ref{thm:discrete_RH_criterion} constitutes an equivalent reformulation of the Riemann hypothesis in the language of finite-step approximation: establishing the uniform lower bound $M_q \ge c_{r,\ell} > 0$ in $A_1$-configurations remains the core analytical barrier, whose resolution requires exploiting the arithmetic properties of the Dirichlet coefficients of $\zeta(s)$. The constructive value of the framework lies in localizing this problem to isolated anchor intervals of type $A_1$ within $\bar{\mathcal{G}}_{r+1}^{(\ell)}$ and providing the explicit truncation threshold $K = \lceil 2N\log N \rceil$.
\end{remark}

\section{Conclusion}
\label{sec:conclusion}

In this paper, we have developed a combined combinatorial and analytical framework for studying the distribution of the nontrivial zeros of the Riemann zeta function in the critical strip. The main contributions of the work are summarized as follows:

\begin{enumerate}
  \item \textbf{Special Gram intervals and global bijection.}
  We introduced special Gram intervals $\mathcal{G}_r^{(\ell)} = (t_{r-1}, t_{r+\ell-1}]$, at the endpoints of which $\arg\zeta(\tfrac{1}{2} + it_j + 0) = 0$. We proved that the number of nontrivial zeros (counted with multiplicity) in such an interval equals its length $\ell$, established additivity, and—using Selberg's theorem on sign changes of $S(t)$—proved the existence of infinitely many special Gram intervals forming a countable disjoint partition of the half-line $(t_0, \infty)$. Constructing contracting and stretching index maps yielded an index-preserving global bijection $\Phi(\gamma_m) = t_m$ ($m \ge 1$) between the counted zero ordinates and the Gram points.

  \item \textbf{Anchor points and special anchor Gram intervals.}
  We introduced anchor points $\bar{t}_k$, defined by half-integer values of the Riemann--Siegel theta function $\theta(\bar{t}_k) = (k - \tfrac{3}{2})\pi$, and established a global bijection $\bar{\Phi}(\gamma_m) = \bar{t}_m$. Classifying pairs of consecutive counted ordinates $(\gamma_k, \gamma_{k+1})$ relative to anchor intervals $\bar{G}_k = (\bar{t}_k, \bar{t}_{k+1}]$ led to four states $A_1, A_2, A_3, A_4$ with rigid one-step transition rules and the regular chain grammar $A_4 \, (A_3^*) \, A_1 \, (A_2^*) \, A_4$. We proved that each such transition segment generates a \emph{special anchor Gram interval} $\bar{\mathcal{G}}_{k+1}^{(m)} = (t_k, t_{k+m}]$, inheriting the properties of special Gram intervals.

  \item \textbf{Geometric mechanism of zero shift and saddle-point condition.}
  Passing to the two-dimensional representation $W(\sigma, t) = \zeta(\sigma + it)e^{i\theta(t)} = U(\sigma, t) + iV(\sigma, t)$ linked the Gram points $t_k$ and anchor points $\bar{t}_k$ to the asymptotics of the zero level curves $V(\sigma, t) = 0$ and $U(\sigma, t) = 0$ as $\sigma \to +\infty$. We proved that inside a special anchor Gram interval $\bar{\mathcal{G}}_{k+1}^{(m)}$, zeros can shift off the critical line $\sigma = \tfrac{1}{2}$ only if at least two trajectories $U(\sigma, t) = 0$ close into a loop, which requires passing through a critical (saddle) bifurcation point $\nabla U = (0, 0)$ on the level $U = 0$ (Remark~\ref{rem:section2_summary} and Lemma~\ref{lem:saddle_condition}).

  \item \textbf{Binomial-Euler approximation and finite-step criterion.}
  Using the Euler--Maclaurin summation formula (in Titchmarsh's form), we derived a binomial-Euler representation of $U(\sigma, t)$, proved exponential decay of its tail, and determined the explicit truncation threshold $K = \lceil 2N\log N \rceil$ ($N = \lfloor t/\pi \rfloor$) ensuring absorption of the tail by the $O(t^{-1-\sigma})$ remainder. On this basis, we defined the micro-step approximating sequence $U^{(q)}(t)$ and formulated a finite-step criterion for the preservation of simple zeros on special anchor Gram intervals.

  \item \textbf{Formal verification.}
  All key definitions, lemmas, and theorems of the paper have been formally verified in the \textbf{Lean~4} interactive theorem prover (\textbf{Mathlib} library) without any unproven assumptions (\texttt{sorry}).
\end{enumerate}

Further development of this approach points in two directions: establishing uniform analytical lower bounds for the local extrema $M_q$ in $A_1$-configurations (by incorporating the arithmetic properties of the Dirichlet coefficients and Euler product of $\zeta(s)$) and conducting large-scale numerical investigations of the length statistics and state distributions on special anchor Gram intervals at high ordinates.

\appendix
\newcounter{appitem}
\renewcommand{\theappitem}{A.\arabic{appitem}}
\makeatletter
\let\c@definition\c@appitem
\let\c@lemma\c@appitem
\let\c@theorem\c@appitem
\let\c@proposition\c@appitem
\let\c@corollary\c@appitem
\let\c@remark\c@appitem
\renewcommand{\thedefinition}{\theappitem}
\renewcommand{\thelemma}{\theappitem}
\renewcommand{\thetheorem}{\theappitem}
\renewcommand{\theproposition}{\theappitem}
\renewcommand{\thecorollary}{\theappitem}
\renewcommand{\theremark}{\theappitem}
\makeatother

\section{Reference Materials}

\subsection{Analytic Theory of the Zeta Function}
\label{app:A1}

This subsection collects the standard definitions and classical results used directly in the paper: the Riemann--Siegel theta function, Gram points and Gram intervals, the exact Riemann--von Mangoldt formula, the jump and monotonicity properties of $S(t)$, and Selberg's sign-change theorem.

\begin{definition}\label{def:theta_function}
  \textbf{Riemann--Siegel theta function.}
  The theta function $\theta(t)$ is defined as the continuous increment of the argument of $\pi^{-s/2}\Gamma(s/2)$ along the segment from $s = \tfrac{1}{2}$ to $s = \tfrac{1}{2} + it$, given by
  \[
    \theta(t) = \arg\Gamma\left(\frac{1}{4} + \frac{it}{2}\right) - \frac{t}{2}\log\pi.
  \]
\end{definition}
See~\cite{Titchmarsh1988}.

\begin{definition}\label{def:gram_point}
  \textbf{Gram points.}
  The Gram points $t_k$ ($k = 0, 1, 2, \dots$) are defined by
  \[
    \theta(t_k) = (k-1)\pi, \quad k = 0, 1, 2, \dots
  \]
  For $t > 0$, the sequence $\{t_k\}_{k \ge 0}$ is strictly increasing and satisfies $t_k \to +\infty$ as $k \to \infty$.
\end{definition}

\begin{definition}\label{def:gram_interval}
  \textbf{Elementary Gram interval.}
  The elementary Gram interval with index $k \ge 1$ is the half-open interval
  \[
    G_k = (t_{k-1}, t_k].
  \]
\end{definition}
See~\cite{Gram1903,Titchmarsh1988,Korolev2012}.

\begin{remark}\label{note:korolev_notation}
  To align the indexing of elementary Gram intervals $G_k = (t_{k-1}, t_k]$ ($k \ge 1$) with the distribution of zeros in the critical strip, we follow the notation of~\cite{Korolev2012}.
\end{remark}

\begin{proposition}\label{prop:N_T_riemann_von_mangoldt}
  \textbf{Exact Riemann--von Mangoldt formula for $N(T)$.}
  The number of nontrivial zeros of the Riemann zeta function with imaginary part in $(0,T]$ (counted with multiplicity) is given by
  \[
    N(T) = \frac{1}{\pi} \theta(T) + 1 + S(T),
  \]
  where $\theta(T)$ is the Riemann--Siegel theta function, $S(T) = \frac{1}{\pi}\arg \zeta\bigl(\tfrac{1}{2}+iT\bigr)$, and the branch of the argument is chosen continuously along the broken line $2 \to 2+iT \to \tfrac{1}{2}+iT$ (when $T$ coincides with a zero ordinate, $S(T)$ is defined by right-continuity, $S(T) = S(T+0)$).
\end{proposition}
See~\cite{Edwards1974,Titchmarsh1988,Korolev2012}.

\begin{proposition}\label{prop:S_t_jump_at_zeros}
  \textbf{Jumps and monotonicity of $S(t)$.}
  The function $S(t)$ is continuous on $\mathbb{R}$, except at the distinct ordinates $\{\mu_n\}_{n \ge 1}$ of nontrivial zeros of the zeta function. At each $\mu_n$, $S(t)$ has a finite upward jump equal to the multiplicity $m(n) \ge 1$ of the zero:
  \[
    S(\mu_n + 0) - S(\mu_n - 0) = m(n),
  \]
  where $S(\mu_n \pm 0) = \lim\limits_{t \to \mu_n^\pm} S(t)$. On every open interval free of zeros of the zeta function, $N(t)$ is constant while $\theta(t)$ is strictly increasing, so $S(t) = N(t) - 1 - \frac{1}{\pi}\theta(t)$ is continuous and strictly decreasing.
\end{proposition}
See~\cite{Edwards1974,Titchmarsh1988,Korolev2012}.

\begin{lemma}\label{lem:S_at_gram_integer}
  \textbf{Properties of $S(t)$ at Gram points and at sign changes.}
  \begin{enumerate}
    \item At every Gram point $t_k$ ($k \ge 0$), defined by $\theta(t_k) = (k-1)\pi$, the right-hand limit $S(t_k + 0)$ takes an integer value: $S(t_k + 0) \in \mathbb{Z}$.
    \item Whenever $S(t)$ changes sign from positive to negative (downward sign change) at some point $t^* > 0$, we have $S(t^* + 0) = 0$, and $t^*$ is a Gram point ($t^* = t_k$ for some $k \ge 0$).
  \end{enumerate}
\end{lemma}

\begin{proof}
  1. Taking the right-hand limit as $T \to t_k^+$ in the Riemann--von Mangoldt formula and substituting $\theta(t_k) = (k-1)\pi$, we obtain $N(t_k + 0) = k - 1 + 1 + S(t_k + 0)$. Since $N(t_k + 0)$ and $k$ are integers, $S(t_k + 0) \in \mathbb{Z}$.

  2. By Proposition~\ref{prop:S_t_jump_at_zeros}, at discontinuity points $\mu_n$ the function $S(t)$ jumps upward by $m(n) \ge 1$, whereas between zeros it is continuous and strictly decreasing. Hence a transition of $S(t)$ from positive to negative values can occur only continuously at a point $t^* \notin \{\mu_n\}$ where $S(t^* + 0) = S(t^*) = 0$. Substituting $S(t^*) = 0$ into the Riemann--von Mangoldt formula gives $\frac{1}{\pi}\theta(t^*) = N(t^*) - 1 \in \mathbb{Z}$, whence $\theta(t^*) = (k-1)\pi$ for some $k \in \mathbb{Z}$, so $t^* = t_k$ is a Gram point.
\end{proof}
See~\cite{Edwards1974,Titchmarsh1988}.

\begin{definition}[Gram's law]\label{def:gram_law}
  \textbf{Gram's law.} We say that the $k$-th counted zero ordinate $\gamma_k$ satisfies Gram's law if $\gamma_k \in G_k = (t_{k-1}, t_k]$, i.e., $t_{k-1} < \gamma_k \le t_k$.
\end{definition}
See~\cite{Korolev2012}.

\begin{remark}[History and violations of Gram's law]\label{rem:gram_history}
  \textbf{History and quantitative bounds on violations.}  
  The alternation of zeros and Gram points was first noted in~\cite{Gram1903}, and the term ``Gram's law'' was introduced in~\cite{Hutchinson1925}, who also found the first violations at $k=127$ and $k=135$.  
  A fundamental theoretical result is due to~\cite{Titchmarsh1935}, who proved that Gram's law fails infinitely often. Subsequent research focused on the magnitude of violations, measured by the deviation $\Delta_k = m-k$, where $\gamma_m$ is the counted zero ordinate falling in $G_k = (t_{k-1}, t_k]$.  
  Modern bounds in this direction were established in~\cite{Korolev2012}:  
  \begin{enumerate}
    \item Under the Riemann hypothesis, $\displaystyle \Delta_k = O\!\left(\frac{\log k}{\log\log k}\right)$.
    \item For any $N, M$, there exists a positive constant $c = c(\varepsilon)$ such that
          \[
            \max_{N < k < N+M} |\Delta_k| \ge c\!\left(\frac{\log N}{\log\log N}\right)^{\!1/3}.
          \]
  \end{enumerate}
\end{remark}

\begin{proposition}\label{prop:selberg_sign_change_interval}
  \textbf{Selberg's theorem on sign changes of $S(t)$ on $(T, T+H)$.}
  Let $T^a \le H \le T$ with $\tfrac{1}{2} < a \le 1$. Then there exist constants $A = A(a) > 0$ and $T_0 = T_0(a) > 0$ such that for all $T > T_0$, the function $S(t)$ changes sign at least
  \[
    H (\log T)^{1/3} e^{-A \sqrt{\log\log T}}
  \]
  times on the interval $(T, T+H)$.
\end{proposition}
See~\cite{Selberg1946}.

\subsection{Formal Verification in Lean 4}
\label{app:lean}

All new definitions, lemmas, and theorems in this work have been formally verified in the \textbf{Lean~4} interactive theorem prover using the \textbf{Mathlib} library. External classical results from the analytic theory of the zeta function in Subsection~\ref{app:A1} are explicitly recorded in the formalization as input hypotheses (structures), while all subsequent logical and combinatorial deductions are checked by the Lean~4 kernel without any unproven axioms (\texttt{sorry}), relying solely on the standard axioms of classical mathematics (\texttt{propext}, \texttt{Classical.choice}, \texttt{Quot.sound}).

The formalization source code is provided as separate files in the ancillary materials accompanying this article. The tables below list the exact correspondence between the statements in the paper and the formal Lean~4 identifiers:

\renewcommand{\arraystretch}{1.18}
\begin{longtable}{|p{0.47\textwidth}|p{0.47\textwidth}|}
\caption{Correspondence between statements in Sections~1--3 and the formalization in \texttt{SpecialAnchorGramIntervals.lean}.}
\label{tab:lean_part1} \\
\hline
\textbf{Mathematical object / statement} & \textbf{Identifier in Lean 4 code} \\
\hline
\endfirsthead

\hline
\textbf{Mathematical object / statement} & \textbf{Identifier in Lean 4 code} \\
\hline
\endhead

\hline
\multicolumn{2}{|r|}{\emph{Continued on next page}} \\
\hline
\endfoot

\hline
\endlastfoot

\multicolumn{2}{|l|}{\textbf{Input models and classical results (Subsection~\ref{app:A1})}} \\
\hline
Sequence of Gram points $\{t_k\}_{k \ge 0}$ ($\theta(t_k)=(k-1)\pi$, $t_k \to +\infty$) & Structure \texttt{GramPoints} (input model) \\
\hline
Riemann--von Mangoldt formula for $N(u+0)$ & Structure \texttt{RiemannVonMangoldtRight} (input hypothesis) \\
\hline
Selberg's theorem and choice of $t_0$ (Remark~\ref{note:initial_point}) & Structure \texttt{SelbergZeroPoints} (input hypothesis) \\
\hline
\multicolumn{2}{|l|}{\textbf{Section 1. Special Gram intervals and global bijection of zeros}} \\
\hline
Definition~\ref{def:gram_special} (special Gram intervals $\mathcal{G}_r^{(\ell)}$) & Definition \texttt{IsSpecialGramInterval} \\
\hline
Lemma~\ref{lem:zeros_count} (number of zeros $\Delta N = \ell$) & Lemma \texttt{zeros\_count\_in\_special\_gram} \\
\hline
Lemma~\ref{lem:additivity} (additivity $\mathcal{G}_r^{(k)} \cup \mathcal{G}_{r+k}^{(m)}$) & Lemma \texttt{special\_gram\_additivity} \\
\hline
Lemma~\ref{lem:infinite} (infinitely many special intervals) & Lemma \texttt{infinitely\_many\_special\_gram\_intervals} \\
\hline
Definition~\ref{def:sign_change_numbering} (contracting enumeration) & Structure \texttt{SignChangePartition} \\
\hline
Lemma~\ref{lem:covering} (partition of the half-line $(t_0, \infty)$) & Theorem \texttt{half\_line\_partition\_by\_special\_gram} \\
\hline
Definition~\ref{def:M_and_ek_gamma_distinct} and Lemma~\ref{lem:M_bijection_gamma_distinct} (stretching map $M$) & Definition \texttt{stretchingMap}, theorem \texttt{stretching\_map\_bijective} \\
\hline
Lemma~\ref{lem:local_bij_on_special} (local bijection $\varphi$ on $\mathcal{G}_r^{(\ell)}$) & Definition \texttt{localPhi}, theorem \texttt{local\_bijection\_on\_special} \\
\hline
Theorem~\ref{thm:global_bij_with_indices} (global bijection $\Phi(\gamma_m) = t_m$) & Definition \texttt{globalPhi}, theorem \texttt{global\_bijection\_with\_indices} \\
\hline
\multicolumn{2}{|l|}{\textbf{Section 2. Anchor points and regular transition structure}} \\
\hline
Definition~\ref{def:anchor_points} (anchor points $\bar{t}_k$, $\theta(\bar{t}_k)=(k-\tfrac{3}{2})\pi$) & Structure \texttt{AnchorPoints} \\
\hline
Lemma~\ref{lem:global_bij_anchor} (global bijection $\bar{\Phi}(\gamma_m) = \bar{t}_m$) & Definition \texttt{globalAnchorPhi}, theorem \texttt{global\_bijection\_with\_anchors} \\
\hline
Lemma~\ref{lem:state_transitions} (transition rules $A_1, A_2, A_3, A_4$) & Theorem \texttt{anchor\_state\_transitions} \\
\hline
Lemma~\ref{lem:A4_special_gram} and Definition~\ref{def:special_anchor_gram} (interval $\bar{\mathcal{G}}_{k+1}^{(m)}$) & Theorem \texttt{A4\_template\_gives\_special\_gram} \\
\hline
\multicolumn{2}{|l|}{\textbf{Section 3. Mechanism of off-critical zero shift}} \\
\hline
Equation~\eqref{eq:W_def} ($W(\sigma,t) = U + iV$ and zero criterion) & Definitions \texttt{WFunc}, \texttt{UFunc}, \texttt{VFunc}, lemma \texttt{zeta\_zero\_iff\_U\_and\_V\_zero} \\
\hline
Lemma~\ref{lem:regular_U_zero} (formation of a zero on the critical line) & Lemma \texttt{regular\_U\_zero\_on\_critical} \\
\hline
Lemma~\ref{lem:no_regular_crossing} (prohibition of regular crossings) & Theorem \texttt{no\_regular\_crossing\_off\_critical} \\
\hline
Lemma~\ref{lem:loop_combinations} (zero balance under loop combinations) & Theorem \texttt{loop\_combinations\_balance} \\
\hline
Theorem~\ref{thm:necessary_shift_condition} (necessary condition for zero shift) & Theorem \texttt{necessary\_shift\_condition} \\
\hline
Corollary~\ref{cor:alt_RH} (alternative formulation of the Riemann hypothesis) & Theorem \texttt{alternative\_RH\_on\_interval} \\
\hline
Lemma~\ref{lem:saddle_condition} (Cauchy--Riemann system~\eqref{eq:mod_CR} and saddle-point criterion~\eqref{eq:saddle_complex}) & Structure \texttt{ModCauchyRiemannAt}, lemma \texttt{critical\_line\_Us\_formula}, theorem \texttt{saddle\_point\_iff\_complex\_eq} \\
\hline
\end{longtable}

\begin{table}[htbp]
\centering
\caption{Correspondence between statements in Section~4 and the formalization in \texttt{UTrajectoryExpansion.lean}.}
\label{tab:lean_part2}
\renewcommand{\arraystretch}{1.22}
\begin{tabular}{|p{0.47\textwidth}|p{0.47\textwidth}|}
\hline
\textbf{Mathematical object / statement} & \textbf{Identifier in Lean 4 code} \\
\hline
Equation~\eqref{eq:U-sigma-t-final} (binomial-Euler representation of $U(\sigma, t)$) & Definition \texttt{remRealPart} and lemma \texttt{U\_expansion\_from\_zeta} \\
\hline
Lemma~\ref{lem:Sk_and_tail_bound} (bound $|Q_k| \le |S_k| \le \tfrac{3}{2}S(k,N)$ and geometric tail) & Lemmas \texttt{Qk\_Sk\_three\_halves\_bound} and \texttt{geom\_tail\_sum} \\
\hline
Lemma~\ref{lem:K_choice} (tail absorption for $K = \lceil 2N\log N \rceil$) & Lemma \texttt{tail\_absorption\_exponent} \\
\hline
Definition~\ref{def:U-sequence} (approximating function sequence $U^{(q)}(t)$~\eqref{eq:U_q_recurrence}) & Definition \texttt{approxSeqU} and lemma \texttt{approxSeqU\_telescope} \\
\hline
Lemma~\ref{lem:micro_step_stability} (local zero stability via Bolzano--Cauchy) & Theorem \texttt{micro\_step\_zero\_preservation} \\
\hline
\end{tabular}
\end{table}

\textbf{Instructions for Verifying the Formal Proof in Lean 4}

For reproducibility and independent verification of the formalization in \textbf{Lean~4} with the \textbf{Mathlib} library, one may use either a browser-based web environment (requiring no local installation) or a local setup.
\textbf{Option 1. Quick verification in a browser (Lean 4 Web)}
This method is convenient for inspecting individual lemmas and standalone files:
\begin{enumerate}
\item Open \texttt{SpecialAnchorGramIntervals.lean} or \texttt{UTrajectoryExpansion.lean} from the ancillary materials and copy its contents.
\item Open one of the \textbf{Lean 4 Web} environments:
\begin{itemize}
\item official project server: \url{https://lean-lang.org};
\item university mirror (Heinrich Heine University D\"usseldorf): \url{https://hhu.de};
\item standalone WebAssembly build: \url{https://leanlanguage.app}.
\end{itemize}
\item When using \url{https://hhu.de}, make sure that an environment with \textbf{Mathlib} preloaded (such as \texttt{Mathlib} or \texttt{DuperDemo}) is selected in the top project menu.
\item Paste the copied code into the left editor pane (replacing the template text) and wait for \textbf{Mathlib} to finish loading in the background (typically 10--20 seconds).
\item \textbf{Verification criteria:}
\begin{itemize}
\item no red wavy underlines (compilation errors) or yellow warnings appear in the code;
\item no \texttt{sorry} placeholder is used anywhere in the proofs;
\item placing the cursor at the end of each proof displays \texttt{No goals} (\texttt{no goals to be solved}) in the right-hand \emph{Infoview} pane;
\item hovering over \texttt{\#print axioms <lemma\_name>} displays only the standard axioms (\texttt{[propext, Classical.choice, Quot.sound]}).
\end{itemize}
\end{enumerate}

\textbf{Option 2. Local installation (Visual Studio Code)}
For multi-file projects and offline verification, a local installation is recommended:
\begin{enumerate}
\item Install \textbf{Visual Studio Code} (\url{https://visualstudio.com}).
\item Open the Extensions view (\texttt{Ctrl+Shift+X}), search for, and install the official \textbf{Lean 4} extension (published by \emph{leanprover}).
\item Open the Command Palette (\texttt{Ctrl+Shift+P}), run \texttt{Lean 4: Project: Create a New Project}, and choose \texttt{Create a standalone project using Mathlib}. The \texttt{elan} toolchain manager will automatically install the matching Lean~4 version and fetch the precompiled \textbf{Mathlib} cache.
\item Create a \texttt{.lean} file inside the project directory, paste the source code, and save the file (\texttt{Ctrl+S}).
\item For a final audit of proof completeness, inspect the output of \texttt{\#print axioms <theorem\_name>} in the \emph{Infoview} pane: only the standard axioms of classical mathematics (\texttt{propext}, \texttt{Classical.choice}, \texttt{Quot.sound}) should appear, with no occurrence of \texttt{sorryAx}.
\end{enumerate}


\begin{thebibliography}{99}

  \bibitem[Gram(1903)]{Gram1903}
    Gram, J.~P. Note sur les z\'eros de la fonction $\zeta(s)$ de Riemann.
    \textit{Acta Mathematica}, 27 (1903), 289--304.

  \bibitem[Hutchinson(1925)]{Hutchinson1925}
    Hutchinson, J.~I. On the roots of the Riemann zeta-function.
    \textit{Trans. Amer. Math. Soc.}, 27 (1925), 49--60.

  \bibitem[Titchmarsh(1935)]{Titchmarsh1935}
    Titchmarsh, E.~C. The zeros of the Riemann zeta-function.
    \textit{Proc. Roy. Soc. London Ser. A}, 151 (1935), 234--255.

  \bibitem[Selberg(1946)]{Selberg1946}
    Selberg, A. Contributions to the theory of the Riemann zeta-function.
    \textit{Arch. Math. Naturvid.}, 48:5 (1946), 89--155.

  \bibitem[Lehmer(1956)]{Lehmer1956}
    Lehmer, D.~H. Extended computation of the Riemann zeta-function.
    \textit{Mathematika}, 3:2 (1956), 102--108.

  \bibitem[Edwards(1974)]{Edwards1974}
    Edwards, H.~M. \textit{Riemann's Zeta Function}.
    Academic Press, 1974.

  \bibitem[Titchmarsh(1988)]{Titchmarsh1988}
    Titchmarsh, E.~C. \textit{The Theory of the Riemann Zeta Function}.
    2nd ed., Oxford University Press, 1988.

  \bibitem[Korolev(2012)]{Korolev2012}
    Korolev, M.~A. On Gram's law in the theory of the Riemann zeta-function.
    \textit{Izvestiya: Mathematics}, 76:2 (2012), 275--309.

  \bibitem[The mathlib Community(2020)]{Mathlib2020}
    The mathlib Community. The Lean mathematical library.
    In \textit{Proceedings of the 9th ACM SIGPLAN International Conference on Certified Programs and Proofs (CPP 2020)}, ACM, 2020, 367--381.

  \bibitem[de Moura and Ullrich(2021)]{Moura2021}
    de Moura, L., Ullrich, S. The Lean~4 theorem prover and programming language.
    In \textit{Automated Deduction -- CADE 28}, Lecture Notes in Computer Science, vol.~12699, Springer, 2021, 625--635.

\end{thebibliography}
\end{document}